\documentclass{article}

\usepackage[T1]{fontenc}
\usepackage{lmodern,authblk}
\usepackage{mathtools,amssymb,amsthm}
\usepackage{enumitem,tikz-cd}
\usepackage{needspace,microtype}
\usepackage[backend=biber,style=numeric,sorting=none,
  giveninits=true,maxbibnames=999,isbn=false]{biblatex}
\AtEveryBibitem{\ifentrytype{misc}{%
    \iffieldundef{eprint}{}{\clearfield{doi}}}{}}
\usepackage{xurl}
\usepackage[hidelinks]{hyperref}
\DeclareFieldFormat{doi}{\url{https://doi.org/#1}}
\usepackage[nameinlink,noabbrev]{cleveref}
\newtheorem{theorem}{Theorem}[section]
\newtheorem{lemma}[theorem]{Lemma}
\newtheorem{proposition}[theorem]{Proposition}
\newtheorem{corollary}[theorem]{Corollary}
\theoremstyle{definition}
\newtheorem{definition}[theorem]{Definition}
\newtheorem{example}[theorem]{Example}
\theoremstyle{remark}
\newtheorem{remark}[theorem]{Remark}
\AddToHook{env/lemma/begin}{\crefalias{theorem}{lemma}}
\AddToHook{env/proposition/begin}{\crefalias{theorem}{proposition}}
\AddToHook{env/corollary/begin}{\crefalias{theorem}{corollary}}
\AddToHook{env/definition/begin}{\crefalias{theorem}{definition}}
\AddToHook{env/example/begin}{\crefalias{theorem}{example}}
\AddToHook{env/remark/begin}{\crefalias{theorem}{remark}}
\numberwithin{equation}{section}
\mathtoolsset{showonlyrefs}

\newcommand{\externalcref}[1]{\csname extc@#1\endcsname}
\expandafter\def\csname%
extc@characterizations:lem:f-g-closure-closure%
\endcsname{Lemma~3.10~\cite{collection:characterizations}}
\expandafter\def\csname%
extc@characterizations:thm:infomorphism-induced-adjunction%
\endcsname{Theorem~3.16~\cite{collection:characterizations}}
\expandafter\def\csname%
extc@characterizations:prop:concept-kernel-congruence%
\endcsname{Proposition~4.6~\cite{collection:characterizations}}
\expandafter\def\csname%
extc@characterizations:thm:concept-quotient-adjoint-equivalence%
\endcsname{Theorem~4.7~\cite{collection:characterizations}}
\expandafter\def\csname%
extc@characterizations:prop:powerset-lifting-functor%
\endcsname{Proposition~4.8~\cite{collection:characterizations}}
\expandafter\def\csname%
extc@characterizations:ex:powerset-lifting-not-full%
\endcsname{Example~4.9~\cite{collection:characterizations}}
\expandafter\def\csname%
extc@characterizations:prop:underlying-binary-chu-functor%
\endcsname{Proposition~4.10~\cite{collection:characterizations}}
\expandafter\def\csname%
extc@characterizations:ex:concept-inclusion-no-adjunction%
\endcsname{Example~4.4~\cite{collection:characterizations}}

\newcommand{\X}{\mathcal{X}}
\newcommand{\Y}{\mathcal{Y}}
\newcommand{\Z}{\mathcal{Z}}
\newcommand{\T}{\mathcal{T}}
\newcommand{\U}{\mathcal{U}}
\newcommand{\V}{\mathcal{V}}
\newcommand{\W}{\mathcal{W}}
\newcommand{\Hc}{\mathcal{H}}
\newcommand{\Pow}{\operatorname{Pow}}
\newcommand{\id}{\operatorname{id}}
\DeclareMathOperator{\Fix}{Fix}
\newcommand{\M}{\mathcal{M}}
\newcommand{\DBond}{\operatorname{DBond}}

\title{Lattice-Theoretic Bonds: Functional Normalization
    and Image Factorization}
\author{Levan Tsinadze}
\affil{Department of Computer Science,\\
    Ivane Javakhishvili Tbilisi State University, Tbilisi, Georgia\\
    \href{mailto:levan.tsinadze@tsu.ge}{%
        \nolinkurl{levan.tsinadze@tsu.ge}}}
\date{}
\hypersetup{pdftitle={Lattice-Theoretic Bonds: Functional Normalization
            and Image Factorization},
    pdfauthor={Levan Tsinadze}}

\begin{document}

\maketitle

\begin{abstract}
    We construct the category of lattice-theoretic formal contexts with bonds
    as morphisms and give an explicit image factorization for every bond. In
    each context the objects and the attributes form complete lattices, and
    incidence is a Galois ideal. A bond is a Galois ideal relating source
    objects to target attributes. Its row generators are closed target intents
    and its column generators are closed source extents. We define composition
    using the Galois connection of the intermediate context and show that the
    incidence relations are identities. Each bond is represented by a unique
    closure-normalized infomorphism on the original carriers. Either component
    determines the bond. Normalized pairs compose as ordinary functions, with
    the context closures as identities. The image of the closed source extents
    under the normalized object map is a complete lattice in the target order.
    Restricting the target to this image while retaining all its attributes
    gives an orthogonal epi--mono factorization. A bond factors through a
    given monomorphism into the same target if and only if its image is
    contained in that of the monomorphism. The subobjects correspond,
    in order, to the subsets of the closed-extent lattice closed under
    arbitrary joins, including the empty join.
\end{abstract}

\noindent\textbf{Keywords:} formal concept analysis; complete lattice;
Galois ideal; bond; infomorphism; image factorization.

\noindent\textbf{Mathematics Subject Classification (2020):}
18A32, 06B23, 06A15, 18B35.

\section{Introduction}\label{sec:introduction}

In a classical formal context a closed intent need not be the intent
of any single object. A bond with such a row has no representative
given by functions on the original objects and attributes
\cite[Definition~4.4 and Proposition~4.5]{munoz-quinones-chu}.
What changes when the objects and attributes already form complete
lattices? For a Galois ideal every row and column is a principal ideal.
The generator of a closed row determines a particular target object,
and the generator of a closed column determines a source attribute.
For a bond $R$ these two assignments give the infomorphism
$(G_{J}\Phi_{R},F_{I}\Psi_{R})$ on the prescribed carriers.

The companion paper shows that each class of parallel infomorphisms
inducing the same map on closed extents has a unique normalized
representative \cite[Proposition~4.6 and the paragraph after
    Theorem~4.7]{collection:characterizations}. We identify these classes
with bonds. Either normalized component determines the bond, and
the row and column generators recover the pair. Thus the quotient keeps the
original contexts and uses ordinary composition of functions, with
the context closures as identities. Kent's quotient uses relational
infomorphisms \cite{characterizations:kent-2002-dcs}.

The same object map $G_{J}\Phi_{R}$ gives a second construction.
Its image on closed source extents is a complete lattice in the target
order. Restricting incidence to this image keeps all target attributes.
\Cref{cor:subcontexts:restriction-image} tests factorization through
an object restriction by closing the retained objects. Among restrictions
to closed objects through which $R$ factors, the image is least under
inclusion.
For any monic bond into the same target,
\Cref{cor:subcontexts:monic-image} reduces factorization to inclusion
of the two images. In particular, every subobject has a representative
obtained by restricting the target to a family of closed extents
and keeping all attributes (\Cref{cor:subcontexts:join-images}).
Restricting the original points of a classical polarity need not
give every subobject \cite[Section~5]{moshier-polarities}.

Moshier's epi--mono factorization of a compatible relation (a classical
bond) uses its incidence context
\cite[Lemmas~2.12--2.13 and Figure~2]{moshier-polarities}.
We give inverse bonds between his context and ours. For $R$ in
Table~\ref{categories:tab:three-element-composition}, his has three
objects and ours two, with the same three attributes.

Classical contexts and bonds form a category equivalent to
$\mathbf{Sup}$, the category of complete lattices and maps preserving
arbitrary joins
\cite[Theorem~24]{quantaloids:tull-2020-monoidal-categories-fca}.
Power contexts recover classical composition and transfer this
equivalence to lattice-theoretic contexts. Normalization gives a
second proof of the equivalence.
Our contribution is to represent bonds on the given lattices by normalized
infomorphisms, construct image contexts in the target and test factorization
through object restrictions and arbitrary monic bonds.

Normalization and image factorization use
$\Phi_{Q\circ R}=\Phi_{Q}G_{J}\Phi_{R}$.
In the middle context $G_{J}$ sends a closed intent to the extent
on which the next bond acts.

\subsection{Organization}\label{sub:organization}

\Cref{sec:related,categories:sec:bonds-on-contexts} give the background.
\Cref{categories:sec:category-of-contexts-and-bonds} defines composition.
The next two sections compare classical and power contexts.
\Cref{sec:bonds-and-infomorphisms,infoquotients:sec:bonds} construct the
representatives and the quotient.
After transposition and duality in \Cref{sec:transposition-and-duality},
\Cref{sec:subcontexts-and-images} constructs the image factorization.
\Cref{sec:discussion} compares Chu reductions and tests when a power
context bond comes from point maps.

\section{Related work}\label{sec:related}
\label{dualbonds:sec:related-work}

Galois ideals describe antitone Galois connections relationally
\cite{characterizations:shmuely-1974-galois-connections}.
Yao, Han, and Wang use them to define lattice-theoretic contexts
\cite{characterizations:FCA_Latt_Theor}. Their Propositions~3.2--3.3 give
singleton recovery for power contexts. Proposition~4.8 and
Theorem~4.11 establish completeness and representation of the associated
concept lattices; Lemma~4.12 and Theorem~4.13 identify their concepts with
those of the underlying classical contexts.

The companion paper \cite{collection:characterizations} asks when a
prescribed function extends to an infomorphism. We use its convention
of arbitrary component functions and its induced concept adjunction.
The underlying notion comes from information flow
\cite{characterizations:barwise-seligman-1997}. Ern{\'e}'s context
categories and Shen and Zhang's concept-lattice functors likewise
separate morphism conventions
\cite{powerfunctors:erne-2014-categories,
    characterizations:shen-zhang-2013-concept-functors}.

Classical bonds, their composition, and their correspondence with
adjunctions are established parts of formal concept analysis. In the
second edition of Ganter and Wille, Definition~61 introduces bonds;
Definition~62, Theorem~18, and Propositions~66 and~69 give their composition
and adjunction correspondence. Definition~64, Theorem~20, and Corollary~2
treat dual bonds and their Galois connections. Proposition~74 gives the
coordinate closure test underlying the complete lattice of dual bonds
\cite{verified:ganter-wille-2024-fca}. Their relational notation writes
the first bond first: their $R\circ Q$ is our $Q\circ R$.
Classical infomorphisms allow arbitrary component maps
\cite[Definition~103 and Proposition~128]{verified:ganter-wille-2024-fca}.
The concept-lattice adjunction does not supply maps between the original
carrier sets; principal closed fibers supply our lattice-carrier
representatives.
Mori identifies bonds with Chu correspondences, gives examples of
correspondences that do not come from point maps, and constructs the
functor from Chu maps
\cite[Theorem~38, Section~3.2 and Propositions~43,~53]
{quantaloids:mori-2008-chu-correspondences}.
His category in Section~4.1 has extensional and intensional contexts as
objects. Theorem~73 gives its equivalence with complete sup-lattices.
For arbitrary classical contexts, Tull gives the bond formulation,
including composition and transpose duality
\cite[Lemmas~14--15 and Theorem~24]
{quantaloids:tull-2020-monoidal-categories-fca}.

Kent associates a bond to each relational infomorphism and identifies
two such infomorphisms when they give the same bond. He also constructs
a closed relational representative for every bond
\cite[arXiv version, p.~6]{characterizations:kent-2002-dcs}.
For contexts with incidences $I$ and $J$, his bond from $J$ to $I$
relates objects of $I$ to attributes of $J$. We write this arrow
$I\to J$ and use pairs of functions in the quotient construction of
\Cref{infoquotients:sec:bonds}.

P\'ocs and P\'ocsov\'a establish the bond--sup-map correspondence and a
category equivalence for generalized one-sided contexts in
Theorems~2--3 \cite{verified:pocs}. Their derivation operators act between
a powerset and a product of complete lattices. Their
Definition~2 and Lemma~3 give the same operator order
$\Phi_{Q}G_{J}\Phi_{R}$ for a composite. Shen, Tao, and Zhang identify
bonds with back diagonals in Proposition~2.3.5 and prove a quantaloid
equivalence in Theorem~3.3.5 \cite{verified:shen}. Their bond direction
is opposite to ours, and the local orders also matter.
Shen also obtains an equivalence with $\mathbf{Sup}$ for closure
spaces and closed continuous relations
\cite[Corollary~4.4.3]{shen-closure-spaces}. In that description a
relation connects two underlying sets of closure spaces. Our bonds
relate the object lattice of one context to the attribute lattice
of another.
For a commutative unital quantale $\mathcal{Q}$, Lai and Pang represent
the formal concept lattice functor by precomposition on intents and
prove directly that the category of back diagonals of
$\mathcal{Q}$-relations is dually equivalent to $\mathcal{Q}$-$\mathbf{Sup}$
\cite[Theorem~3.1 and Proposition~3.2]{lai-pang-back-diagonals}.
\Cref{sub:comparison-scope} computes the greatest elements of the two
closed relational fibers on our carriers.
Resende requires both components of a continuous map to preserve
arbitrary joins in their respective directions
\cite[Definition~4.2]{verified:resende}. We illustrate the difference
after \Cref{bondinfos:prop:bond-induced-concept-adjunction}.
The relation to conceptual structures and Chu constructions is treated
in \cite{dualbonds:krotzsch2005morphisms-in-context,
    dualbonds:chu-spaces-pratt1999chu}.

In Agda, Kahl formalized Jipsen and Moshier's category of algebraic
contexts with relational homomorphisms
\cite{kahl-concept-lattices}. Al-hassy and Kahl
subsequently verified the duality with complete lattices in that
setting \cite{alhassy-kahl-order}. In Lean~4, Hanika's
\texttt{leanFCA} library formalizes classical bonds, their composition
and their bijection with maps preserving arbitrary joins. It also
assigns a bond to each infomorphism and proves that this assignment
preserves composition \cite{hanika-leanfca}.
Our Lean development works with
Galois ideals on specified complete lattices and checks the functional
representatives, image factorization and subobject classification.
The supplement links each numbered result to its Lean declarations.

\section{Lattice-theoretic contexts and bonds}
\label{categories:sec:bonds-on-contexts}

We recall context closures before defining bonds and comparing them with
classical FCA.

\subsection{Contexts, Galois ideals, and induced operators}
\label{categories:sec:fiber-notation}
\label{dualbonds:sec:preliminaries}

All lattices are set-sized and complete: every subset has a join and a
meet. We write $\bigvee$ and
$\bigwedge$ for joins and meets, including $\bigvee\varnothing=\bot$
and $\bigwedge\varnothing=\top$. A map is \emph{antitone} if it reverses
order. A \emph{Galois ideal} $R\subseteq\X\times\V$ is downward closed
in the product order and closed under arbitrary joins in either coordinate
separately, including empty joins. In particular, it contains every
$(\bot_{\X},v)$ and $(A,\bot_{\V})$.

Its rows $R(A)=\{v\mid(A,v)\in R\}$ and columns
$R^{-1}(v)=\{A\mid(A,v)\in R\}$ are principal ideals, with generators
\begin{equation}
    \label{eq:fiber-generators}
    \Phi_{R}(A)=\bigvee R(A),\qquad
    \Psi_{R}(v)=\bigvee R^{-1}(v).
\end{equation}
These joins are also defined for arbitrary relations. For a Galois ideal,
\begin{equation}\label{categories:eq:galois-fiber-characterization}
    (A,v)\in R\iff v\le\Phi_{R}(A)\iff A\le\Psi_{R}(v).
\end{equation}
Thus $\Phi_{R}$ and $\Psi_{R}$ form an antitone Galois connection.
Conversely, such a connection defines a Galois ideal by this equivalence
\cite{characterizations:shmuely-1974-galois-connections,
    characterizations:FCA_Latt_Theor}. We use the notation
${\downarrow}v=\{o\mid o\le v\}$ for a principal ideal.
The Galois maps send arbitrary joins to meets:
\begin{equation}
    \label{eq:joins-to-meets}
    \Phi_{R}\Bigl(\bigvee_{i\in\Lambda}A_{i}\Bigr)
    =\bigwedge_{i\in\Lambda}\Phi_{R}(A_{i}),\qquad
    \Psi_{R}\Bigl(\bigvee_{i\in\Lambda}v_{i}\Bigr)
    =\bigwedge_{i\in\Lambda}\Psi_{R}(v_{i}),
\end{equation}
including empty families
\cite[Proposition~4.4]{characterizations:FCA_Latt_Theor}.
This gives the incidence structures considered here.

\begin{definition}[Lattice-theoretic context]
    \label{dualbonds:def:lattice-theoretic-context}
    A \emph{lattice-theoretic formal context}, or simply a
    \emph{lattice-theoretic context}, is a triple
    $\mathbb{K}=(\X,\U,I)$ in which $\X$ and $\U$ are complete lattices
    and $I\subseteq\X\times\U$ is a Galois ideal.
\end{definition}

For incidence, write $F_{I}=\Phi_{I}\colon\X\to\U$ and
$G_{I}=\Psi_{I}\colon\U\to\X$. Juxtaposition denotes composition,
with the rightmost map applied first. The Galois identities
\begin{equation}\label{categories:eq:context-triple-identities}
    F_{I}G_{I}F_{I}=F_{I},\qquad G_{I}F_{I}G_{I}=G_{I}
\end{equation}
make $c_{I}=G_{I}F_{I}$ and $d_{I}=F_{I}G_{I}$ closure operators:
they are monotone, extensive, and idempotent. Their fixed points are the
\emph{closed extents} and \emph{closed intents}, respectively.
A \emph{formal concept} is a pair $(A,u)$ with $F_{I}(A)=u$ and
$G_{I}(u)=A$. The concepts form a complete lattice $\mathcal{C}_{I}$ under
$(A,u)\le(B,w)\iff A\le B\iff w\le u$
\cite[Proposition~4.8]{characterizations:FCA_Latt_Theor}.
On closed extents, meets are ambient meets and joins are ambient joins
followed by $c_{I}$.

\subsection{Bonds and closure conditions}\label{categories:sec:bond-definition}
A bond requires its row generators to be closed target intents and its
column generators to be closed source extents.

\begin{definition}[Bond]\label{dualbonds:def:bond}
    A \emph{bond} from $\mathbb{K}=(\X,\U,I)$ to
    $\mathbb{L}=(\Y,\V,J)$ is a Galois ideal
    $R\subseteq\X\times\V$ satisfying
    \begin{equation}\label{categories:eq:bond-closure-conditions}
        \begin{aligned}
            F_{J}G_{J}(\Phi_{R}(A)) & = \Phi_{R}(A),
            \qquad \forall A \in \X,                 \\
            G_{I}F_{I}(\Psi_{R}(v)) & = \Psi_{R}(v),
            \qquad \forall v \in \V.
        \end{aligned}
    \end{equation}
    We write $R\colon(\X,\U,I)\to(\Y,\V,J)$ for such a bond.
\end{definition}

The following diagram locates its underlying relation; the diagonal arrow
denotes a relation, while the horizontal arrows denote antitone maps:
\begin{equation}
    \label{eq:galois-diagram}
    \begin{tikzcd}[column sep=large, row sep=large]
        \X \arrow[r, bend left=18, "F_{I}"'']
        \arrow[dr, "R"''] &
        \U \arrow[l, bend left=18, "G_{I}"'] \\
        \Y \arrow[r, bend left=18, "F_{J}"''] &
        \V \arrow[l, bend left=18, "G_{J}"']
    \end{tikzcd}
\end{equation}
Closedness of $\Psi_{R}(v)$ gives
$A\le\Psi_{R}(v)\iff c_{I}(A)\le\Psi_{R}(v)$; dually for attributes.
Hence
\begin{equation}
    \label{eq:bond-input-closures}
    \Phi_{R}c_{I}=\Phi_{R},\qquad \Psi_{R}d_{J}=\Psi_{R}.
\end{equation}
These input-closure identities will be used alongside the closed-value
conditions in the definition.

\subsection{Classical contexts and power contexts}
\label{categories:sec:classical-specialization}
A \emph{classical formal context} $(X,U,M)$ consists of sets and a
relation $M\subseteq X\times U$. Its derivations are
\begin{equation}
    \label{eq:power-derivations}
    \begin{aligned}
        F_{M}(A)=A^{\uparrow_{M}}
         & =\{a\in U\mid (x,a)\in M\text{ for all }x\in A\}, \\
        G_{M}(S)=S^{\downarrow_{M}}
         & =\{x\in X\mid (x,a)\in M\text{ for all }a\in S\}.
    \end{aligned}
\end{equation}
We write $(\cdot)^{\prime\prime}_{M}$ for either double-derivation closure.
Classical concepts are mutually deriving extent--intent pairs
\cite[Definitions~20--23]{verified:ganter-wille-2024-fca}.
For contexts $(X,U,M)$ and $(Y,V,N)$, a \emph{classical bond} is a
relation $R\subseteq X\times V$ whose rows are closed $N$-intents and
whose columns are closed $M$-extents
\cite[Definition~12]{quantaloids:tull-2020-monoidal-categories-fca}.

The \emph{power context} of $(X,U,M)$ is
$\Pow(X,U,M)=(\mathcal{P}(X),\mathcal{P}(U),I_{M})$, where powersets
are ordered by inclusion and
\begin{equation}
    \label{eq:power-incidence}
    I_{M}=M^{\mathcal{P}}
    =\{(A,S)\mid A\times S\subseteq M\}.
\end{equation}
Its induced maps are precisely $F_{M}$ and $G_{M}$. More generally, the
\emph{rectangle lift} of $R\subseteq X\times V$ is
\begin{equation}
    \label{eq:rectangle-lift}
    (A,T)\in\widehat{R}\iff A\times T\subseteq R.
\end{equation}
It is a Galois ideal: downward closure and closure under unions in either
coordinate follow directly, also for empty families. Singleton recovery
is the correspondence of
\cite[Propositions~3.2--3.3]{characterizations:FCA_Latt_Theor}; we allow
empty carrier sets as well.

\begin{proposition}[Singleton determination]
    \label{categories:prop:singleton-determination-powersets}
    Let $K\subseteq \mathcal{P}(X)\times \mathcal{P}(V)$ be a Galois ideal,
    and define
    \begin{equation}
        \label{eq:singleton-recovery}
        R_{K}=\{(x,v)\in X\times V\mid(\{x\},\{v\})\in K\}.
    \end{equation}
    Then $K=\widehat{R_{K}}$.  In particular, a Galois ideal between powersets
    is uniquely determined by its singleton pairs.
\end{proposition}

\begin{proof}
    For nonempty $X$ and $V$, this is
    \cite[Proposition~3.3]{characterizations:FCA_Latt_Theor}, with $R_{K}$
    as the recovered point relation. If either carrier is empty, closure
    under empty joins forces $K=\mathcal{P}(X)\times\mathcal{P}(V)$;
    this is exactly the rectangle lift of the empty relation.
\end{proof}

This correspondence also preserves and reflects the bond conditions.

\begin{theorem}[Classical bond correspondence]
    \label{categories:thm:classical-specialization-equivalence-to-lt-bonds}
    A relation $R\subseteq X\times V$ is a classical bond if and only if the
    lifted relation $\widehat{R}\subseteq\mathcal{P}(X)\times\mathcal{P}(V)$
    is a lattice-theoretic bond from
    $(\mathcal{P}(X),\mathcal{P}(U),I_{M})$ to
    $(\mathcal{P}(Y),\mathcal{P}(V),I_{N})$ in the sense of
    \eqref{categories:eq:bond-closure-conditions}.
\end{theorem}

\begin{proof}
    The rectangle lift is already a Galois ideal. Its generators are
    \begin{equation}
        \label{eq:lifted-generators}
        \Phi_{\widehat{R}}(A)=\bigcap_{x\in A}R(x),\qquad
        \Psi_{\widehat{R}}(T)=\bigcap_{v\in T}R^{-1}(v).
    \end{equation}
    If $R$ is a classical bond, these intersections are closed, including
    empty intersections, so both lattice-theoretic bond conditions hold.
    Conversely, those conditions at $A=\{x\}$ and $T=\{v\}$ say that
    $R(x)=\Phi_{\widehat{R}}(\{x\})$ and
    $R^{-1}(v)=\Psi_{\widehat{R}}(\{v\})$ are closed. This is exactly
    the classical bond condition.
\end{proof}

The two results give a bijection between classical bonds and
lattice-theoretic bonds between the associated power contexts. We next
check compatibility with composition.

\section{Composition and the category of bonds}
\label{categories:sec:category-of-contexts-and-bonds}

Composition must reconcile the row of the first bond with the
column of the second. The Galois connection of the middle context
lets us compute the composite from either side.

\subsection{Row and column formulas for composition}
\label{categories:sec:composition-characterizations}
Let $R \colon (\X, \U, I) \to (\Y, \V, J)$
and $Q \colon (\Y, \V, J) \to (\Z, \W, L)$ be bonds.

For $A\in\X$, the first bond determines the closed intent
$\Phi_{R}(A)$ of the middle context. Applying $G_{J}$ gives the
corresponding closed extent, to which the second bond can be applied.

\begin{definition}[Composition of bonds]
    \label{categories:def:composition-bonds}
    The composite of $R$ followed by $Q$ is the relation
    \begin{equation}\label{categories:eq:composition-bonds}
        Q \circ R = \{
        (A, w) \in \X \times \W \mid
        (G_{J}(\Phi_{R}(A)), w) \in Q
        \}.
    \end{equation}
\end{definition}

For every $A\in\X$ and $w\in\W$, we have
\begin{equation}\label{categories:eq:equiv-notions-composition}
    \begin{aligned}
        (G_{J}(\Phi_{R}(A)),w)\in Q
         & \Leftrightarrow G_{J}(\Phi_{R}(A))\le\Psi_{Q}(w) \\
         & \Leftrightarrow F_{J}(\Psi_{Q}(w))\le\Phi_{R}(A)
        \Leftrightarrow (A,F_{J}(\Psi_{Q}(w)))\in R.
    \end{aligned}
\end{equation}
The outer steps use \eqref{categories:eq:galois-fiber-characterization}
for $Q$ and $R$, respectively. For the middle step, apply $F_{J}$ to the
first inequality and, conversely, $G_{J}$ to the second. Both maps reverse
order, and the bond conditions \eqref{categories:eq:bond-closure-conditions}
give $F_{J}G_{J}\Phi_{R}(A)=\Phi_{R}(A)$ and
$G_{J}F_{J}\Psi_{Q}(w)=\Psi_{Q}(w)$.

The resulting formulas for $Q\circ R$ use only joins of fibers;
the Galois-ideal and bond properties will be proved in
\Cref{categories:sec:closure-under-composition}.

\begin{corollary}[Operators of a composite]
    \label{categories:cor:galois-connection-composition-phi-and-psi}
    For the composable bonds $R,Q$ above,
    \begin{equation}
        \label{eq:composite-generators}
        \Phi_{Q \circ R} = \Phi_{Q}\circ G_{J}\circ \Phi_{R},
        \qquad
        \Psi_{Q \circ R} = \Psi_{R}\circ F_{J}\circ \Psi_{Q}.
    \end{equation}
\end{corollary}
\begin{proof}
    The definition and the equivalent column description in
    \eqref{categories:eq:equiv-notions-composition} give
    \begin{equation}
        \label{eq:composite-fibers}
        (Q\circ R)(A)=Q(G_{J}(\Phi_{R}(A))),
        \qquad
        (Q\circ R)^{-1}(w)=R^{-1}(F_{J}(\Psi_{Q}(w))).
    \end{equation}
    Taking joins of these fibers gives the two operator identities.
\end{proof}

To illustrate \eqref{categories:eq:equiv-notions-composition},
let $\X=\U=\{0<1<2\}$ and put
$I=\{(A,u)\mid A+u\le2\}$. Here addition refers to the displayed integer
labels. This relation is a Galois ideal, with
$F_{I}(A)=2-A$ and $G_{I}(u)=2-u$, so both context closures are the
identity. Define two relations on this context by
$R=\{(A,u)\mid u\le\Phi_{R}(A)\}$ and
$Q=\{(A,u)\mid u\le\Phi_{Q}(A)\}$, using the values in
Table~\ref{categories:tab:three-element-composition}. Each displayed row map is
antitone and sends $0$ to $2$. On a finite chain these properties imply
preservation of all joins as meets, including the empty join. Consequently
both relations are Galois ideals and, since the closures are identities,
both are bonds.

\begin{table}[htbp]
    \centering
    \caption{Bond composition on a three-element chain.}
    \label{categories:tab:three-element-composition}
    \begin{tabular}{c|ccccc}
        $A$ & $F_{I}(A)$ & $\Phi_{R}(A)$ & $\Phi_{Q}(A)$
            & $\Phi_{Q\circ R}(A)$ & $\Phi_{R\circ Q}(A)$ \\
        \hline
        $0$ & $2$ & $2$ & $2$ & $2$ & $2$ \\
        $1$ & $1$ & $1$ & $2$ & $2$ & $2$ \\
        $2$ & $0$ & $1$ & $0$ & $2$ & $1$
    \end{tabular}
\end{table}

The last two columns follow from
$\Phi_{Q\circ R}(A)=\Phi_{Q}(2-\Phi_{R}(A))$ and the analogous formula
with $R$ and $Q$ interchanged. Thus $Q\circ R=\X\times\U$, whereas
$(2,2)\notin R\circ Q$. Since the object and attribute
carriers coincide in this example, ordinary existential composition of
these relations is also defined. It gives the full relation in either
order because $0$ is a witness for every pair. The derivation through the
middle context is therefore essential. This example also lies outside the
power-context special case, since a three-element chain is not a powerset
lattice.

\subsection{Compatibility with classical composition}
\label{categories:sec:compatibility-with-classical-bond-composition}

For classical bonds
$R\colon(X,U,M)\to(Y,V,N)$ and $Q\colon(Y,V,N)\to(Z,W,L)$,
we write $Q\circ R$ for Ganter and Wille's $R\circ Q$
\cite[Definition~62 and Proposition~68]{verified:ganter-wille-2024-fca}.
See also \cite[Lemma~15 and the preceding composition
    formula]{quantaloids:tull-2020-monoidal-categories-fca} and the Chu
correspondence formulation in
\cite{quantaloids:mori-2008-chu-correspondences}.
The extent derived from the row $R(x)$ determines the composite.
\begin{equation}\label{categories:eq:classical-bond-composition}
    Q \circ R
    =
    \{(x,w)\in X\times W \mid
    \forall y \in G_{N}(R(x)),\ (y,w)\in Q\}.
\end{equation}
Equivalently, the middle extent is contained in the $w$-column:
\begin{equation}\label{categories:eq:classical-bond-composition-ineq}
    (x,w)\in Q\circ R
    \iff G_{N}(R(x))\subseteq Q^{-1}(w).
\end{equation}
This is $x^{RN}\subseteq w^{Q}$ in Ganter--Wille notation.
First we compare the two compositions on power contexts.
\Cref{powerfunctors:prop:bond-composition-compatibility} treats
general lattice carriers.

\begin{theorem}[Compatibility with classical composition]
    \label{categories:thm:classical-bond-composition-equiv-def}
    For the classical bonds above and any $x\in X$, $w\in W$,
    \begin{equation}
        \label{eq:singleton-composition}
        (x,w)\in Q\circ R
        \iff (\{x\},\{w\})\in\widehat{Q}\circ\widehat{R}.
    \end{equation}
\end{theorem}

\begin{proof}
    Since $\Phi_{\widehat{R}}(\{x\})=R(x)$,
    \eqref{categories:eq:composition-bonds} gives
    \begin{equation}
        \label{eq:singleton-composite-test}
        \begin{aligned}
            (\{x\},\{w\})\in\widehat{Q}\circ\widehat{R}
             & \iff (G_{N}(R(x)),\{w\})\in\widehat{Q}  \\
             & \iff G_{N}(R(x))\times\{w\}\subseteq Q.
        \end{aligned}
    \end{equation}
    This is precisely the classical test for $(x,w)\in Q\circ R$.
\end{proof}

For arbitrary subsets $A\subseteq X$ and $T\subseteq W$ the same
power construction \cite{characterizations:FCA_Latt_Theor} gives
\begin{equation}
    \label{eq:lifted-composite-test}
    (A,T)\in\widehat{Q}\circ\widehat{R}
    \iff G_{N}(\Phi_{\widehat{R}}(A))\subseteq\Psi_{\widehat{Q}}(T).
\end{equation}
To apply singleton determination we first check closure under composition.

\subsection{Closure under composition}
\label{categories:sec:closure-under-composition}
The two order comparisons in
\eqref{categories:eq:equiv-notions-composition}
give downward closure and closure under joins in each coordinate.

\begin{proposition}[Galois-ideal property of the composite]
    \label{categories:prop:comp-bonds-galois-ideal}
    Let $R \colon (\X, \U, I) \to (\Y, \V, J)$
    and $Q \colon (\Y, \V, J) \to (\Z, \W, L)$ be bonds.
    Then $Q \circ R \subseteq \X \times \W$ is a Galois ideal.
\end{proposition}
\begin{proof}
    If $(A,w)\in Q\circ R$ and $(B,o)\le(A,w)$, antitonicity gives
    \begin{equation}
        \label{eq:middle-extent-order}
        G_{J}\Phi_{R}(B)\le G_{J}\Phi_{R}(A)
        \le\Psi_{Q}(w)\le\Psi_{Q}(o).
    \end{equation}
    Thus $(B,o)\in Q\circ R$ by
    \eqref{categories:eq:equiv-notions-composition}.
    Now suppose $(A_{i},w)\in Q\circ R$ for each $i\in\Lambda$ and
    $(A,w_{j})\in Q\circ R$ for each $j\in\Delta$. Taking meets in
    the two comparisons and using antitone Galois connections gives
    \begin{equation}
        \label{eq:composite-column-bound}
        \begin{aligned}
            F_{J}(\Psi_{Q}(w)) & \le
            \bigwedge_{i\in\Lambda}\Phi_{R}(A_{i})
            =\Phi_{R}\Bigl(\bigvee_{i\in\Lambda}A_{i}\Bigr), \\
            G_{J}(\Phi_{R}(A)) & \le
            \bigwedge_{j\in\Delta}\Psi_{Q}(w_{j})
            =\Psi_{Q}\Bigl(\bigvee_{j\in\Delta}w_{j}\Bigr).
        \end{aligned}
    \end{equation}
    Hence $(\bigvee_{i\in\Lambda}A_{i},w)\in Q\circ R$ and
    $(A,\bigvee_{j\in\Delta}w_{j})\in Q\circ R$. Both join
    arguments include the empty family, completing the Galois-ideal axioms.
\end{proof}

It remains to check that the row and column joins are closed in the target
and source contexts, respectively.

\begin{theorem}[Closure of bonds under composition]
    \label{categories:thm:comp-bonds-bond}
    Let $R \colon (\X, \U, I) \to (\Y, \V, J)$
    and $Q \colon (\Y, \V, J) \to (\Z, \W, L)$ be bonds.
    Then $Q \circ R \subseteq \X \times \W$ is a bond.
\end{theorem}
\begin{proof}
    Proposition~\ref{categories:prop:comp-bonds-galois-ideal} gives the
    Galois-ideal property. By
    \Cref{categories:cor:galois-connection-composition-phi-and-psi},
    each row generator of $Q\circ R$ is a value of $\Phi_{Q}$ and
    each column generator is a value of $\Psi_{R}$. These are closed
    in $\W$ and $\X$, respectively, since $Q$ and $R$ are bonds.
\end{proof}

We can now pass from singleton pairs to arbitrary subsets.

\begin{corollary}[Equality of classical and lifted composition]
    \label{categories:cor:classical-lifted-composition-equality}
    For classical bonds $R$ and $Q$ as in
    Theorem~\ref{categories:thm:classical-bond-composition-equiv-def},
    \begin{equation}
        \label{eq:composite-lift}
        \widehat{\,Q\circ R\,}=\widehat{Q}\circ\widehat{R},
    \end{equation}
    where the composition on the left is classical and the composition on the
    right is lattice-theoretic.
\end{corollary}

\begin{proof}
    Both sides are Galois ideals, the left by construction and the
    right by \Cref{categories:prop:comp-bonds-galois-ideal}.
    They agree on singleton pairs by
    \Cref{categories:thm:classical-bond-composition-equiv-def}, hence
    on all subsets by
    \Cref{categories:prop:singleton-determination-powersets}.
\end{proof}

Together with the classical bond correspondence, this equality will
show that the power-context construction defines a full and faithful functor.

\subsection{Identity bonds and associativity}
\label{categories:sec:identity-and-associativity}
Since $\Phi_{I}=F_{I}$ and $\Psi_{I}=G_{I}$, the Galois identities
\eqref{categories:eq:context-triple-identities} make the incidence
$I$ a bond from its context to itself.

\begin{proposition}[Incidence bonds are identities]
    \label{categories:prop:identity-bonds}
    Let $R \colon (\X, \U, I) \to (\Y, \V, J)$ be a bond.
    Then $J \circ R = R$ and $R \circ I = R$.
\end{proposition}
\begin{proof}
    Since $\Psi_{R}(v)$ and $\Phi_{R}(A)$ are closed, monotonicity
    and extensivity of the closures give, by
    \eqref{categories:eq:equiv-notions-composition},
    \begin{equation}\label{categories:eq:right-identity-membership}
        (A,v)\in R \iff A\le\Psi_{R}(v) \iff c_{I}(A)\le\Psi_{R}(v) \iff
        (A,v)\in R\circ I.
    \end{equation}
    Dually,
    \begin{equation}\label{categories:eq:left-identity-membership}
        (A,v)\in R \iff v\le\Phi_{R}(A) \iff d_{J}(v)\le\Phi_{R}(A) \iff
        (A,v)\in J\circ R.
    \end{equation}
    Both equivalences hold for every $(A,v)\in\X\times\V$.
\end{proof}

\begin{proposition}[Associativity of bond composition]
    \label{categories:prop:associativity-of-composition}
    Let
    \begin{equation}\label{categories:eq:associativity-bond-types}
        \begin{aligned}
            R & \colon (\X, \U, I) \to (\Y, \V, J), \quad
            Q \colon (\Y, \V, J) \to (\Z, \W, L) \quad \text{and} \\
            K & \colon (\Z, \W, L) \to (\T, \Hc, M)
        \end{aligned}
    \end{equation}
    be bonds.
    Then $K\circ(Q\circ R)$ and $(K\circ Q)\circ R$ are bonds, and
    \begin{equation}\label{categories:eq:associativity}
        K \circ (Q \circ R) = (K \circ Q) \circ R.
    \end{equation}
\end{proposition}
\begin{proof}
    By Theorem~\ref{categories:thm:comp-bonds-bond}, all intermediate and
    iterated composites are bonds.

    For $A\in\X$ and $h\in\Hc$, expanding both composites gives
    \begin{equation}\label{categories:eq:associativity-membership}
        \begin{aligned}[b]
            (A,h)\in K\circ(Q\circ R)
             & \Leftrightarrow (G_{L}(\Phi_{Q\circ R}(A)),h)\in K           \\
             & \Leftrightarrow (G_{L}(\Phi_{Q}(G_{J}(\Phi_{R}(A)))),h)\in K \\
             & \Leftrightarrow (G_{J}(\Phi_{R}(A)),h)\in K\circ Q
            \Leftrightarrow (A,h)\in(K\circ Q)\circ R.
        \end{aligned}
    \end{equation}
    The second step uses the row formula in \eqref{eq:composite-generators}.
\end{proof}

This defines $\mathbf{LTBond}$ with incidence identities.
Write $\mathbf{Bond}$ for the classical category with composition
\eqref{categories:eq:classical-bond-composition} and incidence identities.
The assignments
\begin{equation}\label{categories:eq:classical-realization-diagram}
    E(X,U,M)=\Pow(X,U,M),\qquad E(R)=\widehat{R}
\end{equation}
preserve identities by definition and composition by
\Cref{categories:cor:classical-lifted-composition-equality}.

\begin{corollary}[Full and faithful classical realization]
    \label{categories:cor:classical-realization-full-faithful}
    The power-context functor
    \begin{equation}\label{categories:eq:classical-realization-functor}
        E\colon\mathbf{Bond}\longrightarrow
        \mathbf{LTBond}
    \end{equation}
    is full and faithful, and its image is the full subcategory of
    associated power contexts.
\end{corollary}

\begin{proof}
    By \Cref{categories:prop:singleton-determination-powersets}, every
    bond between power contexts is the lift of a unique point relation.
    This relation is a classical bond by
    \Cref{categories:thm:classical-specialization-equivalence-to-lt-bonds}.
    Thus restriction to singleton pairs inverts $E$ on each hom-set.
\end{proof}

It remains to compare an arbitrary lattice-theoretic context with
a power context by means of bonds.

\section{Equivalences of bond categories}
\label{powerfunctors:sec:lattice-theoretic-contexts-bonds}

Passing to underlying classical contexts and then to power contexts gives
equivalences of bond categories. We construct their natural comparison
maps explicitly.

\subsection{Underlying contexts and principal ideals}
\label{powerfunctors:subsec:lattice-theoretic-contexts}

The two constructions act on carriers as follows:
\begin{equation}\label{powerfunctors:eq:two-step-passage}
    (\X,\U,I)\xrightarrow{\mathsf{U}}(|\X|,|\U|,I)
    \xrightarrow{\Pow}
    (\mathcal{P}(|\X|),\mathcal{P}(|\U|),I^{\mathcal{P}}).
\end{equation}
Here $|\X|$ and $|\U|$ denote the underlying sets. The following
derivation formulas give the closed-set correspondence of
\cite[Lemma~4.12 and Theorem~4.13]{characterizations:FCA_Latt_Theor}.

\begin{lemma}[Principal-ideal form of classical derivation]
    \label{powerfunctors:lem:principal-derivations}
    Let $(\X,\U,I)$ be a lattice-theoretic context.  For all
    $S\subseteq|\X|$ and $T\subseteq|\U|$,
    \begin{equation}
        \label{eq:principal-derivations}
        \begin{aligned}
            S^{\uparrow_{I}}
             & =\mathord{\downarrow} F_{I}(\bigvee S),
             &
            S^{\uparrow_{I}\downarrow_{I}}
             & =\mathord{\downarrow} G_{I}F_{I}(\bigvee S), \\
            T^{\downarrow_{I}}
             & =\mathord{\downarrow} G_{I}(\bigvee T),
             &
            T^{\downarrow_{I}\uparrow_{I}}
             & =\mathord{\downarrow} F_{I}G_{I}(\bigvee T).
        \end{aligned}
    \end{equation}
    Thus classical extents and intents are principal ideals generated
    by $c_{I}$-closed and $d_{I}$-closed elements, respectively.
\end{lemma}

\begin{proof}
    Join closure gives $u\in S^{\uparrow_{I}}\iff(\bigvee S,u)\in I$,
    so the first formula follows from the principal-fiber description.
    The row argument gives the formula for $T^{\downarrow_{I}}$.
    Applying these formulas twice gives double derivation; its fixed
    points are the principal ideals with closed generators. Empty
    families are included throughout.
\end{proof}

The domains of the derivation operators distinguish the two steps
in \eqref{powerfunctors:eq:two-step-passage}.

\begin{remark}[Underlying and power contexts]
    \label{powerfunctors:rem:not-literal-identification}
    In $\mathsf{U}(\X,\U,I)$, subsets occur as arguments of derivation; in
    $\Pow(\mathsf{U}(\X,\U,I))$, they are carrier elements. Singleton recovery
    preserves incidence information, but does not identify these two objects.
\end{remark}

We first compare the arrows before and after forgetting the orders.

\subsection{Underlying bonds and composition}
\label{powerfunctors:subsec:classical-lattice-bonds}

Let $(\X,\U,I)$ and $(\Y,\V,J)$ be lattice-theoretic contexts.
Principal ideals identify the two bond conditions of
\Cref{categories:sec:classical-specialization,%
    categories:sec:bond-definition} on their underlying relations.

\begin{theorem}[Equivalence of bond conditions]
    \label{powerfunctors:thm:bond-condition-equivalence}
    For a relation $R\subseteq\X\times\V$, the following are equivalent:
    \begin{enumerate}[label=(\alph*)]
        \item $R$ is a lattice-theoretic bond from $(\X,\U,I)$ to
              $(\Y,\V,J)$;
        \item the same relation $R$ is a classical bond from
              $\mathsf{U}(\X,\U,I)$ to $\mathsf{U}(\Y,\V,J)$; explicitly, every
              $R(A)$, $A\in\X$, is a closed $J$-intent and every $R^{-1}(v)$,
              $v\in\V$, is a closed $I$-extent.
    \end{enumerate}
\end{theorem}

\begin{proof}
    For a lattice-theoretic bond, the fibers are
    \begin{equation}
        R(A)={\downarrow}\Phi_{R}(A),\qquad
        R^{-1}(v)={\downarrow}\Psi_{R}(v).
        \label{powerfunctors:eq:bond-principal-fibers}
    \end{equation}
    Their generators are closed, so the principal-ideal lemma makes
    these classical closed intents and extents.

    Conversely, suppose that $R$ is a classical bond. The joins
    $\Phi_{R}(A)$ and $\Psi_{R}(v)$ exist for any relation. Applying
    the lemma to the closed fibers gives
    \begin{equation}\label{powerfunctors:eq:closed-principal-fibers}
        R(A)={\downarrow}F_{J}G_{J}\Phi_{R}(A),
        \qquad
        R^{-1}(v)={\downarrow}G_{I}F_{I}\Psi_{R}(v).
    \end{equation}
    All fibers are therefore lower sets closed under arbitrary joins.
    Lowering each coordinate in turn gives product downward closure;
    the fiber join rules give the remaining Galois-ideal axioms.
    Taking joins in the displayed equalities gives both bond closure
    identities.
\end{proof}

To compare composition, write $\circ_{\mathrm{c}}$
and $\circ_{\ell}$. Their defining formulas are
\eqref{categories:eq:classical-bond-composition-ineq} and
\eqref{categories:eq:composition-bonds}, respectively. Thus
$(A,w)\in Q\circ_{\mathrm{c}}R$ means
$R(A)^{\downarrow_{J}}\subseteq Q^{-1}(w)$.

\begin{proposition}[Compatibility of composition]
    \label{powerfunctors:prop:bond-composition-compatibility}
    For lattice-theoretic bonds
    $R\colon(\X,\U,I)\to(\Y,\V,J)$ and
    $Q\colon(\Y,\V,J)\to(\Z,\W,L)$,
    \begin{equation}
        \label{eq:underlying-composites}
        Q\circ_{\mathrm{c}}R=Q\circ_{\ell}R
    \end{equation}
    as relations between the underlying carrier sets.
\end{proposition}

\begin{proof}
    The principal-ideal lemma gives
    $R(A)^{\downarrow_{J}}={\downarrow}G_{J}\Phi_{R}(A)$, whereas
    $Q^{-1}(w)={\downarrow}\Psi_{Q}(w)$. Thus
    \begin{equation}
        \label{eq:underlying-composition-test}
        R(A)^{\downarrow_{J}}\subseteq Q^{-1}(w)
        \iff G_{J}\Phi_{R}(A)\le\Psi_{Q}(w)
        \iff(G_{J}\Phi_{R}(A),w)\in Q.
    \end{equation}
    The two ends are the classical and lattice-theoretic tests for
    membership in the composite.
\end{proof}

The hom-set identification therefore respects the category structure.

\begin{theorem}[Underlying bond functor]
    \label{powerfunctors:thm:underlying-bond-functor}
    The assignments
    \begin{equation}
        \label{eq:underlying-bond-functor}
        \mathsf{U}_{\mathrm{Bond}}(\X,\U,I)=(|\X|,|\U|,I),
        \qquad
        \mathsf{U}_{\mathrm{Bond}}(R)=R
    \end{equation}
    define a full and faithful functor
    $\mathsf{U}_{\mathrm{Bond}}\colon
        \mathbf{LTBond}\longrightarrow\mathbf{Bond}$.
\end{theorem}

\begin{proof}
    The bond-condition theorem identifies the hom-sets. Incidence
    identities are unchanged, and the preceding proposition gives
    compatibility with composition.
\end{proof}

We can now lift the underlying relation to the two power contexts.

\subsection{Lifting bonds to power contexts}
\label{powerfunctors:subsec:power-context-bonds}

Write $\mathsf{J}\colon\mathbf{PowBond}\hookrightarrow\mathbf{LTBond}$
for the inclusion of the full subcategory of power contexts. Restricting
the codomain of $E$ in
\Cref{categories:cor:classical-realization-full-faithful} gives an
equivalence $\mathsf{E}_{\mathrm{Bond}}\colon
    \mathbf{Bond}\to\mathbf{PowBond}$, since every power context occurs.

\begin{theorem}[Power-context bond functor]
    \label{powerfunctors:thm:power-bond-functor}
    The assignments
    \begin{equation}\label{powerfunctors:eq:power-bond-assignments}
        \mathsf{P}_{\mathrm{Bond}}(\X,\U,I)
        =\Pow\bigl(\mathsf{U}(\X,\U,I)\bigr),
        \qquad
        \mathsf{P}_{\mathrm{Bond}}(R)=\widehat{R}
    \end{equation}
    define a full and faithful functor
    $\mathsf{P}_{\mathrm{Bond}}\colon
        \mathbf{LTBond}\longrightarrow\mathbf{PowBond}$.
\end{theorem}

\begin{proof}
    The assignments are exactly
    $\mathsf{P}_{\mathrm{Bond}}
        =\mathsf{E}_{\mathrm{Bond}}\mathsf{U}_{\mathrm{Bond}}$.
    Both factors are full and faithful functors by the preceding results,
    so their composite is too.
\end{proof}

On morphisms, $\mathsf{U}_{\mathrm{Bond}}$
retains $R\subseteq\X\times\V$, whereas $\mathsf{P}_{\mathrm{Bond}}$
uses $\widehat{R}\subseteq\mathcal{P}(|\X|)\times\mathcal{P}(|\V|)$.
We next compare the objects themselves by inverse bonds.

\subsection{Adjoint equivalences of bond categories}
\label{powerfunctors:subsec:bond-adjoint-equivalences}

Natural comparison bonds give the equivalences, starting with classical
contexts.

\begin{proposition}[Classical comparison]
    \label{powerfunctors:prop:classical-comparison}
    For a classical context $K=(X,U,I)$, define
    \begin{equation}
        \label{eq:classical-comparison-bonds}
        \begin{gathered}
            \lambda^{\mathrm{c}}_{K}\colon K\longrightarrow
            \mathsf{U}_{\mathrm{Bond}}\mathsf{J}\mathsf{E}_{\mathrm{Bond}}(K)
            \quad \text{by} \quad
            (x,T)\in\lambda^{\mathrm{c}}_{K}
            \Longleftrightarrow \{x\}\times T\subseteq I, \\
            \rho^{\mathrm{c}}_{K}\colon
            \mathsf{U}_{\mathrm{Bond}}\mathsf{J}\mathsf{E}_{\mathrm{Bond}}(K)
            \longrightarrow K
            \quad \text{by} \quad
            (S,u)\in\rho^{\mathrm{c}}_{K}
            \Longleftrightarrow S\times\{u\}\subseteq I.
        \end{gathered}
    \end{equation}
    These are natural, mutually inverse classical bonds.  In particular,
    \begin{equation}
        \label{eq:classical-unit}
        \operatorname{Id}_{\mathbf{Bond}}
        \cong
        \mathsf{U}_{\mathrm{Bond}}\mathsf{J}\mathsf{E}_{\mathrm{Bond}}.
    \end{equation}
\end{proposition}

\begin{proof}
    The four fibers are $\mathcal{P}(\{x\}^{\uparrow_{I}})$,
    $T^{\downarrow_{I}}$, $S^{\uparrow_{I}}$, and
    $\mathcal{P}(\{u\}^{\downarrow_{I}})$, all closed in their respective
    contexts. Classical composition gives
    \begin{equation}
        \label{eq:classical-inverse-test}
        \begin{aligned}
            x(\rho^{\mathrm{c}}_{K}\circ\lambda^{\mathrm{c}}_{K})u
             & \iff\{x\}^{\uparrow_{I}\downarrow_{I}}
            \subseteq\{u\}^{\downarrow_{I}}\iff xIu,  \\
            S(\lambda^{\mathrm{c}}_{K}\circ\rho^{\mathrm{c}}_{K})T
             & \iff S^{\uparrow_{I}\downarrow_{I}}
            \subseteq T^{\downarrow_{I}}\iff S\times T\subseteq I.
        \end{aligned}
    \end{equation}
    Here a derivation in the power context gives the powerset of the
    corresponding classical derivation. For $R\colon K\to L$, write
    $H=\mathsf{U}_{\mathrm{Bond}}\mathsf{J}\mathsf{E}_{\mathrm{Bond}}$.
    With $K=(X,U,I)$ and $L=(Y,V,J)$, the left composite
    below tests $T\subseteq R(x)^{\downarrow_{J}\uparrow_{J}}$.
    The right tests $\{x\}^{\uparrow_{I}\downarrow_{I}}\times T
        \subseteq R$. Closed rows and columns, respectively, give
    \begin{equation}
        \label{eq:classical-naturality}
        (x,T)\in\lambda^{\mathrm{c}}_{L}\circ R
        \iff T\subseteq R(x)
        \iff (x,T)\in H(R)\circ\lambda^{\mathrm{c}}_{K}.
    \end{equation}
    Taking inverse components gives naturality of $\rho^{\mathrm{c}}$.
\end{proof}

For a lattice-theoretic context $C=(\X,\U,I)$, abbreviate
\begin{equation}
    \label{eq:power-comparison-context}
    C^{\mathcal{P}}
    :=\mathsf{J}\mathsf{P}_{\mathrm{Bond}}(C)
    =\Pow(\mathsf{U}(C)).
\end{equation}
Define relations
\begin{equation}
    \label{eq:power-comparison-bonds}
    \begin{aligned}
        \lambda_{C}\colon C            & \longrightarrow C^{\mathcal{P}},
                                       & (A,T)\in\lambda_{C}
                                       & \Longleftrightarrow
        \{A\}\times T\subseteq I,                                         \\
        \rho_{C}\colon C^{\mathcal{P}} & \longrightarrow C,
                                       & (S,u)\in\rho_{C}
                                       & \Longleftrightarrow
        S\times\{u\}\subseteq I.
    \end{aligned}
\end{equation}
Here $A\in\X$, $u\in\U$, $S\subseteq|\X|$, and $T\subseteq|\U|$.

\begin{proposition}[Canonical power-context comparison]
    \label{powerfunctors:prop:canonical-power-comparison}
    The relations $\lambda_{C}$ and $\rho_{C}$ are lattice-theoretic bonds,
    natural in $C$, and are mutually inverse:
    \begin{equation}
        \rho_{C}\circ\lambda_{C}=I,
        \qquad
        \lambda_{C}\circ\rho_{C}=I^{\mathcal{P}}.
        \label{powerfunctors:eq:comparison-bonds-inverse}
    \end{equation}
    Consequently,
    \begin{equation}
        \label{eq:power-unit}
        \lambda\colon
        \operatorname{Id}_{\mathbf{LTBond}}
        \xRightarrow{\ \cong\ }
        \mathsf{J}\mathsf{P}_{\mathrm{Bond}}
    \end{equation}
    is a natural isomorphism with inverse $\rho$.
\end{proposition}

\begin{proof}
    For $K=\mathsf{U}_{\mathrm{Bond}}(C)$, the underlying relations
    $\lambda_{C},\rho_{C}$ are exactly
    $\lambda^{\mathrm{c}}_{K},\rho^{\mathrm{c}}_{K}$.
    Full faithfulness of $\mathsf{U}_{\mathrm{Bond}}$ lifts these classical
    bonds uniquely and reflects their inverse and naturality equations.
    Their row joins are
    $\Phi_{\lambda_{C}}(A)=I(A)$ and
    $\Phi_{\rho_{C}}(S)=F_{I}(\bigvee S)$.
    The power lift satisfies
    \begin{equation}
        \mathsf{P}_{\mathrm{Bond}}(\lambda_{C})=\lambda_{C^{\mathcal{P}}},
        \qquad
        \mathsf{P}_{\mathrm{Bond}}(\rho_{C})=\rho_{C^{\mathcal{P}}}.
        \label{powerfunctors:eq:comparison-coherence}
    \end{equation}
    In the first identity, both sides relate $S$ to a family of
    attribute sets exactly when every element of $S$ has every
    attribute in their union. For the second identity take the union
    of the object sets instead.
\end{proof}

The classical and lattice-theoretic comparisons are related by
\begin{align}
    \mathsf{U}_{\mathrm{Bond}}(\lambda_{C})
     & =\lambda^{\mathrm{c}}_{\mathsf{U}_{\mathrm{Bond}}(C)},
     &
    \mathsf{U}_{\mathrm{Bond}}(\rho_{C})
     & =\rho^{\mathrm{c}}_{\mathsf{U}_{\mathrm{Bond}}(C)}, \notag \\
    \mathsf{J}\mathsf{E}_{\mathrm{Bond}}(\lambda^{\mathrm{c}}_{K})
     & =\lambda_{\mathsf{J}\mathsf{E}_{\mathrm{Bond}}(K)},
     &
    \mathsf{J}\mathsf{E}_{\mathrm{Bond}}(\rho^{\mathrm{c}}_{K})
     & =\rho_{\mathsf{J}\mathsf{E}_{\mathrm{Bond}}(K)}.
    \label{powerfunctors:eq:classical-comparison-coherence}
\end{align}
These identities supply the triangle identities for the adjunctions.

\begin{theorem}[Adjoint equivalences]
    \label{powerfunctors:thm:bond-adjoint-equivalences}
    The bond categories are equivalent:
    \begin{equation}
        \label{eq:bond-equivalences}
        \mathbf{Bond}\simeq\mathbf{LTBond}\simeq\mathbf{PowBond}.
    \end{equation}
    More precisely, the functors above can be equipped as adjoint equivalences
    in both directions:
    \begin{equation}
        \mathsf{P}_{\mathrm{Bond}}\dashv\mathsf{J}
        \dashv\mathsf{P}_{\mathrm{Bond}},
        \qquad
        \mathsf{J}\mathsf{E}_{\mathrm{Bond}}
        \dashv\mathsf{U}_{\mathrm{Bond}}
        \dashv\mathsf{J}\mathsf{E}_{\mathrm{Bond}}.
        \label{powerfunctors:eq:ambidextrous-adjunctions}
    \end{equation}
\end{theorem}

\begin{proof}
    For $\mathsf{P}_{\mathrm{Bond}}\dashv\mathsf{J}$, use unit
    $\lambda_{C}$ and counit $\rho_{\mathsf{J} D}$ at a power context
    $D$. Their inverses give the reverse adjunction. The triangle
    identities follow from
    \eqref{powerfunctors:eq:comparison-bonds-inverse} and
    \eqref{powerfunctors:eq:comparison-coherence}.
    The classical comparison gives the other two adjunctions in the same
    way, with triangles supplied by
    \eqref{powerfunctors:eq:classical-comparison-coherence}.
\end{proof}

By \cite[Theorem~24]{quantaloids:tull-2020-monoidal-categories-fca}
all three categories are equivalent to $\mathbf{Sup}$. On lattice
carriers the functor takes $(\X,\U,I)$ to $\Fix(c_{I})$ and $R$ to
$A\mapsto G_{J}\Phi_{R}(A)$
(\Cref{bondinfos:prop:bond-induced-concept-adjunction}).
Classical self-duality
\cite[Lemmas~14--15]{quantaloids:tull-2020-monoidal-categories-fca}
also transfers to $\mathbf{PowBond}$ and $\mathbf{LTBond}$ up to
equivalence. \Cref{dualbonds:sec:self-duality} gives strict dualities
for $\mathbf{LTBond}$ and $\mathbf{LTInfo}$.

\section{Infomorphisms of lattice-theoretic contexts}
\label{powerfunctors:sec:lattice-theoretic-contexts-info}

We recall the functional comparisons from
\cite{collection:characterizations} and adapt the power lift to
lattice-theoretic source contexts.

\subsection{Infomorphisms and the underlying-context functor}
\label{powerfunctors:subsec:underlying-info-functor}

The incidence condition relates two functions running in opposite
directions.

\begin{definition}[Infomorphism]
    \label{powerfunctors:def:infomorphism}
    An \emph{infomorphism} $(f,g)\colon(X,U,I)\to(Y,V,J)$ between
    classical contexts consists of functions $f\colon X\to Y$ and
    $g\colon V\to U$ satisfying
    \begin{equation}
        (f(x),v)\in J
        \quad\Longleftrightarrow\quad
        (x,g(v))\in I
        \label{powerfunctors:eq:classical-infomorphism}
    \end{equation}
    for every $x\in X$ and $v\in V$. For lattice-theoretic contexts,
    the component functions remain arbitrary.
\end{definition}

Infomorphisms compose by
\begin{equation}
    (h,p)\circ(f,g)=(hf,gp),
    \label{powerfunctors:eq:infomorphism-composition}
\end{equation}
with identity $(\id_{X},\id_{U})$. Write $\mathbf{Info}$ and
$\mathbf{LTInfo}$ for the classical and lattice-theoretic categories.
The closure operators of \Cref{categories:sec:fiber-notation} satisfy
the following identities by
\externalcref{characterizations:lem:f-g-closure-closure}.

\begin{lemma}[Closure invariance of normalized components]
    \label{powerfunctors:lem:closure-invariance}
    Let $(f,g)$ be an infomorphism from $(\X,\U,I)$ to $(\Y,\V,J)$.
    Then
    \begin{equation}
        \label{eq:infomorphism-closure}
        c_{J}fc_{I}=c_{J}f,
        \qquad d_{I}gd_{J}=d_{I}g.
    \end{equation}
\end{lemma}

These identities will determine the normalized identity morphisms in
\Cref{infoquotients:sec:bonds}. Boolean-valued incidence identifies
$\mathbf{Info}$ with the category $\mathbf{Chu}_{2}$ of binary Chu spaces,
preserving component maps and composition.
Thus \externalcref{characterizations:prop:underlying-binary-chu-functor}
gives the following comparison.

\begin{theorem}[Underlying infomorphism functor]
    \label{powerfunctors:thm:underlying-info-functor}
    Forgetting the lattice orders defines a full and faithful functor
    $\mathsf{U}_{\mathrm{Info}}\colon\mathbf{LTInfo}\to\mathbf{Info}$,
    with $\mathsf{U}_{\mathrm{Info}}(\X,\U,I)=(|\X|,|\U|,I)$ and
    $\mathsf{U}_{\mathrm{Info}}(f,g)=(f,g)$.
\end{theorem}

An inverse infomorphism lifts uniquely along $\mathsf{U}_{\mathrm{Info}}$.

\begin{corollary}[Isomorphisms]
    \label{powerfunctors:cor:infomorphism-isomorphisms}
    The functor $\mathsf{U}_{\mathrm{Info}}$ preserves and reflects
    isomorphisms. An infomorphism $(f,g)$ is invertible if and only if
    both components are bijections.
\end{corollary}

\begin{proof}
    Full faithfulness gives the first assertion. For bijective $f,g$,
    substitution of $x=f^{-1}(y)$ and $v=g^{-1}(u)$ in the incidence
    law makes $(f^{-1},g^{-1})$ an inverse infomorphism. Conversely,
    any inverse inverts both components.
\end{proof}

The next passage replaces the component functions by maps on subsets.

\subsection{Lifting infomorphisms to power contexts}
\label{powerfunctors:subsec:power-context-infomorphisms}

Write $f_{\#}(S)=f[S]$ and $g_{\#}(T)=g[T]$ for direct images, and let
$\mathbf{PowInfo}$ be the full subcategory of $\mathbf{LTInfo}$ on power
contexts.

\begin{theorem}[Power-context infomorphism functor]
    \label{powerfunctors:thm:power-info-functor}
    The assignments
    \begin{equation}
        \label{eq:power-info-lift}
        \mathsf{P}_{\mathrm{Info}}(\X,\U,I)
        =\Pow\bigl(\mathsf{U}(\X,\U,I)\bigr),\qquad
        \mathsf{P}_{\mathrm{Info}}(f,g)=(f_{\#},g_{\#})
    \end{equation}
    define a faithful functor
    $\mathsf{P}_{\mathrm{Info}}\colon\mathbf{LTInfo}\to\mathbf{PowInfo}$
    that is not full in general.
\end{theorem}

\begin{proof}
    Compose $\mathsf{U}_{\mathrm{Info}}$ with the faithful direct-image
    lift of \externalcref{characterizations:prop:powerset-lifting-functor}
    and restrict the codomain to $\mathbf{PowInfo}$.

    For non-fullness, equip the singleton and two-element carriers in
    \externalcref{characterizations:ex:powerset-lifting-not-full}
    with their chain orders. Total incidence gives lattice-theoretic
    contexts, so the same counterexample applies to this composite.
\end{proof}

For two fixed power contexts, a functional pair comes from point maps
exactly when both components preserve arbitrary unions and take
singletons to singletons. Indeed, if $H(\{x\})=\{f(x)\}$, union
preservation gives $H(S)=\bigcup_{x\in S}\{f(x)\}=f[S]$, including
$S=\varnothing$. Apply this to both components. The incidence law
on singleton rectangles then gives the point infomorphism law. Conversely,
direct images have both properties.

\section{Bonds and infomorphisms}\label{sec:bonds-and-infomorphisms}

Incidence determines a bond from a functional infomorphism. In the other
direction, the closed row and column generators of a lattice-theoretic
bond give maps between its original complete-lattice carriers. We examine
both constructions and the normalization produced by their round trip.

\subsection{Induced bonds}
\label{bondinfos:sec:infomorphism-induced-bonds}
\label{bondinfos:sec:from-infomorphisms-to-bonds}

For classical contexts the incidence induced by a Chu map is a bond
\cite[Proposition~5.3]{munoz-quinones-chu}. On lattice carriers its
row and column generators can be read from the two component maps.

\begin{definition}[Induced bond]
    \label{infoquotients:def:infomorphism-generated-bond}
    For an infomorphism $(f,g):(\X,\U,I)\to(\Y,\V,J)$, define
    \begin{equation}\label{bondinfos:eq:infomorphism-induced-bond}
        R_{f,g}=\{(A,v)\in\X\times\V\mid(f(A),v)\in J\}.
    \end{equation}
\end{definition}

Its rows and columns inherit closed generators from the two incidences.

\begin{theorem}[Bond induced by an infomorphism]
    \label{bondinfos:thm:infomorphism-induced-bond}
    Let $(f, g) \colon (\X, \U, I) \to (\Y, \V, J)$ be an infomorphism.
    Then $R=R_{f,g} \subseteq \X \times \V$ defined
    by~\eqref{bondinfos:eq:infomorphism-induced-bond} is a bond.
    Moreover, its row and column maps satisfy
    \begin{equation}
        \label{bondinfos:eq:infomorphism-induced-bond-galois-closure}
        \Phi_{R}(A) = F_{J}(f(A))
        \quad\text{and}\quad
        \Psi_{R}(v) = G_{I}(g(v))
        \qquad(A\in\X,\ v\in\V).
    \end{equation}
\end{theorem}
\begin{proof}
    Each row of $R$ is a row of $J$, while the infomorphism law identifies
    each column with a column of $I$:
    \begin{equation}
        \label{eq:induced-fibers}
        R(A)={\downarrow}F_{J}(f(A)),\qquad
        R^{-1}(v)={\downarrow}G_{I}(g(v)).
    \end{equation}
    These fibers are lower sets closed under arbitrary joins. Thus $R$ is
    a Galois ideal with the stated row and column generators. By the
    Galois identities,
    \begin{equation}
        \label{eq:induced-closures}
        \begin{aligned}
            F_{J}G_{J}\Phi_{R} & =F_{J}G_{J}F_{J}f=F_{J}f=\Phi_{R}, \\
            G_{I}F_{I}\Psi_{R} & =G_{I}F_{I}G_{I}g=G_{I}g=\Psi_{R}.
        \end{aligned}
    \end{equation}
    These are the two bond conditions.
\end{proof}

The induced bond depends only on the closed values $G_{J}F_{J}f(A)$ and
$F_{I}G_{I}g(v)$, so distinct raw pairs may induce the same relation.

\subsection{Functoriality of the induced-bond construction}
\label{bondinfos:sec:from-infomorphisms-to-bonds-cat}

The induced incidence respects the categorical operations.

\begin{theorem}[Induced-bond functor]
    \label{bondinfos:prop:infomorphism-identity}
    \label{bondinfos:prop:infomorphism-composition}
    \label{bondinfos:thm:infomorphism-to-bond-functor}
    The assignment $\mathbb{E}\colon\mathbf{LTInfo}\to\mathbf{LTBond}$,
    identical on objects and given by $\mathbb{E}(f,g)=R_{f,g}$ on arrows,
    is a functor.
\end{theorem}
\begin{proof}
    Identity pairs induce the incidence relation, which is the identity
    bond by Proposition~\ref{categories:prop:identity-bonds}.
    For composable $(f,g)$ and $(h,p)$, put $R=\mathbb{E}(f,g)$ and
    $Q=\mathbb{E}(h,p)$, with middle incidence $J$ and target incidence $L$.
    The column generator $G_{J}(p(w))$ is $c_{J}$-closed.
    The composition formula
    and infomorphism laws therefore give
    \begin{equation}
        \label{eq:induced-composition}
        \begin{aligned}
            (A,w)\in Q\circ R
             & \iff(c_{J}f(A),p(w))\in J \\
             & \iff(f(A),p(w))\in J
            \iff(h(f(A)),w)\in L.
        \end{aligned}
    \end{equation}
    The last condition defines $\mathbb{E}(hf,gp)$.
\end{proof}

Normalization identifies the fibers of $\mathbb{E}$ on each hom-set;
\eqref{bondinfos:diag:classical-power-comparison} compares the classical
and power-context constructions.

\subsection{Canonical functional representatives}
\label{bondinfos:sec:bond-induced-infomorphisms}
For a bond $R\colon(\X,\U,I)\to(\Y,\V,J)$, applying the context
Galois maps to its closed generators gives carrier maps without a choice
of representatives.
\label{bondinfos:sec:from-bonds-to-infomorphisms}

\begin{definition}[Canonical functional representative]
    \label{infoquotients:def:bond-generated-infomorphism}
    Put
    \begin{equation}\label{infoquotients:eq:bond-generated-infomorphism}
        f_{R}=G_{J}\Phi_{R}:\X\to\Y,\qquad
        g_{R}=F_{I}\Psi_{R}:\V\to\U.
    \end{equation}
\end{definition}

The bond closure conditions make these maps compatible with incidence.

\begin{theorem}[Infomorphism induced by a bond]
    \label{bondinfos:thm:bond-induced-infomorphism}
    Let $R \subseteq \X \times \V$ be a bond between lattice-theoretic
    contexts $(\X,\U,I)$ and $(\Y,\V,J)$. The maps in
    \eqref{infoquotients:eq:bond-generated-infomorphism} define an
    infomorphism $(f_{R},g_{R}):(\X,\U,I)\to(\Y,\V,J)$.
\end{theorem}

\begin{proof}
    The principal-fiber characterization and
    \eqref{categories:eq:bond-closure-conditions} give, for
    $A\in\X$ and $v\in\V$,
    \begin{equation}
        \label{eq:representative-incidence}
        \begin{aligned}
            (f_{R}(A),v)\in J
             & \iff v\le F_{J}G_{J}\Phi_{R}(A)
            \iff v\le\Phi_{R}(A)\iff(A,v)\in R, \\
            (A,g_{R}(v))\in I
             & \iff A\le G_{I}F_{I}\Psi_{R}(v)
            \iff A\le\Psi_{R}(v)\iff(A,v)\in R.
        \end{aligned}
    \end{equation}
    The common last condition proves the infomorphism law.
\end{proof}

The two translations recover a bond exactly, but close the values of a raw
functional pair.

\begin{proposition}[Round-trip normalization]
    \label{bondinfos:prop:bond-infomorphism-round-trip}
    \label{infoquotients:prop:bond-functional-representative}
    Write $\mathsf{M}(R)=(f_{R},g_{R})$ for the canonical
    representative. For every bond $R$ and infomorphism $(f,g)$,
    \begin{equation}\label{bondinfos:eq:round-trip-normalization}
        \mathbb{E}(\mathsf{M}(R))=R,
        \qquad
        \mathsf{M}(\mathbb{E}(f,g))
        =\bigl(c_{J}f,d_{I}g\bigr).
    \end{equation}
\end{proposition}

\begin{proof}
    The preceding incidence calculation gives $\mathbb{E}\mathsf{M}(R)=R$.
    For $S=\mathbb{E}(f,g)$, substituting the generators from
    \eqref{bondinfos:eq:infomorphism-induced-bond-galois-closure}
    into \eqref{infoquotients:eq:bond-generated-infomorphism} gives
    $\mathsf{M}(S)=(G_{J}F_{J}f,F_{I}G_{I}g)=(c_{J}f,d_{I}g)$.
\end{proof}

The reverse round trip singles out the following class of infomorphisms.

\begin{definition}[Normalized infomorphism]
    \label{bondinfos:def:normalized-infomorphism}
    Let $(f,g)\colon(\X,\U,I)\to(\Y,\V,J)$ be an infomorphism.
    We say that $(f,g)$ is \emph{closure-normalized} when
    \begin{equation}
        \label{eq:representative-closed-values}
        G_{J}F_{J}f=f
        \qquad\text{and}\qquad
        F_{I}G_{I}g=g.
    \end{equation}
    Thus each value of $f$ is a closed target extent and each value of $g$ is
    a closed source intent.
\end{definition}

Normalization therefore removes the ambiguity in functional representatives.

\begin{corollary}[Hom-set classification by normalization]
    \label{bondinfos:cor:normalized-infomorphisms-bonds}
    For fixed contexts $(\X,\U,I)$ and $(\Y,\V,J)$, the assignments
    \begin{equation}
        \label{eq:normalized-bijection}
        (f,g)\longmapsto\mathbb{E}(f,g),
        \qquad
        R\longmapsto\mathsf{M}(R)
    \end{equation}
    restrict to mutually inverse bijections between the set of
    closure-normalized infomorphisms and the set of bonds from the first
    context to the second.
\end{corollary}

\begin{proof}
    The Galois identities make $\mathsf{M}(R)$ normalized. Both inverse
    identities now follow from
    Proposition~\ref{bondinfos:prop:bond-infomorphism-round-trip}.
\end{proof}

\Cref{infoquotients:sec:bonds} gives the categorical interpretation and
identifies the normalized identity morphisms.

\subsection{The induced concept-lattice adjunction}
\label{bondinfos:sec:bond-inf-ind-adj}

The infomorphism adjunction is
\externalcref{characterizations:thm:infomorphism-induced-adjunction}.
For the canonical representative it gives the carrier-level version of
\cite[Proposition~66]{verified:ganter-wille-2024-fca}.

\begin{proposition}[Concept-lattice adjunction induced by a bond]
    \label{bondinfos:prop:bond-induced-concept-adjunction}
    Let $R\subseteq\X\times\V$ be a bond with canonical infomorphism
    $(f_{R},g_{R})$ from
    Theorem~\ref{bondinfos:thm:bond-induced-infomorphism}. Then $R$ induces an
    adjunction
    \begin{equation}
        \label{eq:concept-adjunction}
        \varphi_{R} \dashv \psi_{R}
        \colon
        \mathcal{C}_{I}\rightleftarrows \mathcal{C}_{J},
    \end{equation}
    where
    \begin{equation}
        \label{eq:concept-adjoints}
        \varphi_{R}(A,u)=(G_{J}\Phi_{R}(A),\Phi_{R}(A)),\qquad
        \psi_{R}(B,v)=(\Psi_{R}(v),F_{I}\Psi_{R}(v)).
    \end{equation}
\end{proposition}

\begin{proof}
    Apply the cited theorem to $(f_{R},g_{R})$. Its adjoint maps have
    components $c_{J}f_{R},F_{J}f_{R}$ and $G_{I}g_{R},d_{I}g_{R}$.
    Substituting $f_{R}=G_{J}\Phi_{R}$ and $g_{R}=F_{I}\Psi_{R}$,
    the Galois identities and bond closures reduce these to the displayed
    pairs.
\end{proof}

Between the closed-extent lattices $f_{R}$ preserves all joins by
adjunction. On the original carriers it need not preserve even the
empty join. Take two copies of the two-element chain with total
incidence $I$.
For the identity bond $I$, the map $f_{I}=c_{I}$ is constant at
$\top$, since every object has every attribute. Thus
$f_{I}(\bot)=\top\ne\bot$.

\subsection{A classical bond without a functional representative}
\label{bondinfos:sec:case-study-classical-fca}

For classical contexts, a closed row need not be a point intent
\cite{characterizations:Kroetzsch2005Morphisms}. For an earlier example
see \cite[Example~4.3]{munoz-quinones-chu}. Here only the row obstructs
representation.

\begin{example}[A classical bond without a functional representative]
    \label{bondinfos:ex:minimal-counterexample}
    Let $\mathbb{K}_{1}=(X,U,I)$ and $\mathbb{K}_{2}=(Y,V,J)$ be
    classical contexts with
    \begin{equation}
        \label{eq:point-obstruction-contexts}
        \begin{aligned}
            X & =\{1\},   & U & =\{c,d\}, & I & =\{(1,c)\},       \\
            Y & =\{x,y\}, & V & =\{a,b\}, & J & =\{(x,a),(y,b)\}.
        \end{aligned}
    \end{equation}
    There is an infomorphism from $\mathbb{K}_{1}$ to $\mathbb{K}_{2}$,
    but none induces the classical bond $R=X\times V$.
\end{example}
\begin{proof}
    The maps $f(1)=x$, $g(a)=c$, $g(b)=d$ satisfy the incidence law
    and induce the row $\{a\}$. The full row $R(1)=V$ is closed since
    $G_{J}(V)=\varnothing$ and $F_{J}(\varnothing)=V$. Both columns
    equal $I^{-1}(c)=X$, hence are closed. Thus $R$ is a bond, but
    neither $x$ nor $y$ has both attributes.
\end{proof}

For classical infomorphisms, write $E_{\beta}(f,g)=R_{f,g}$,
where $xR_{f,g}v$ means $J(f(x),v)$. Rows are object intents in the
target, and the infomorphism law identifies columns with attribute extents
in the source, so this relation is a classical bond. The example shows
that $E_{\beta}$ need not be surjective on hom-sets.

The assignment preserves identities. For composable infomorphisms
$(f,g)$ and $(h,p)$, write $J$ and $L$ for the middle and target
incidences. Classical composition gives
\begin{equation}
    \label{eq:point-bond-composite}
    \begin{aligned}
        x\bigl(E_{\beta}(h,p)\circ E_{\beta}(f,g)\bigr)w
         & \iff p(w)\in
        (\{f(x)\}^{\uparrow_{J}})^{\downarrow_{J}\uparrow_{J}} \\
         & \iff J(f(x),p(w))\iff L(h(f(x)),w).
    \end{aligned}
\end{equation}
Thus $E_{\beta}\colon\mathbf{Info}\to\mathbf{Bond}$ is a functor.
Let $E_{\tau}$ be the direct-image lift of classical infomorphisms to
power contexts. With the inclusion of
\Cref{powerfunctors:subsec:power-context-bonds}, the classical bond
lift is $E_{\xi}=\mathsf{J}\circ\mathsf{E}_{\mathrm{Bond}}$.
These functors form a commutative square.
\begin{equation}
    \label{bondinfos:diag:classical-power-comparison}
    \begin{tikzcd}[column sep=large, row sep=large]
        \mathbf{Info} \arrow[r, "E_{\tau}"]
        \arrow[d, "E_{\beta}"'] &
        \mathbf{LTInfo} \arrow[d, "\mathbb{E}"] \\
        \mathbf{Bond} \arrow[r, "E_{\xi}"'] & \mathbf{LTBond}.
    \end{tikzcd}
\end{equation}
Indeed, for $S\subseteq X$ and $T\subseteq V$, both paths have incidence
$f_{\#}(S)\times T\subseteq J$, equivalently
$S\times T\subseteq R_{f,g}$. The canonical representatives satisfy
$\mathsf{M}(I)=(c_{I},d_{I})$; \Cref{infoquotients:sec:bonds} gives their
category structure.

\section{Bonds as a quotient of infomorphisms}
\label{infoquotients:sec:bonds}

We compare the raw infomorphism category with its quotient by equality of
induced bonds, beginning with terminality.

\subsection{The terminal-object obstruction}
\label{infoquotients:sec:functional-infomorphisms}

Arbitrary component functions can retain choices invisible to incidence.
For $\mathbf{LTInfo}$ this already obstructs terminality.
\label{infoquotients:subsec:functional-failure-of-completeness}

\begin{proposition}[Absence of a terminal object]
    \label{infoquotients:prop:infomorphism-category-not-complete}
    The category
    $\mathbf{LTInfo}$, with unrestricted functions as the
    components of its infomorphisms, has no terminal
    object.  Consequently, it is not complete.
\end{proposition}

\begin{proof}
    Take a complete lattice $\U$ with at least two elements and the total
    context $\mathbb{U}_{\U}=(\mathbf{1},\U,\mathbf{1}\times\U)$.
    If $\mathbb{T}=(\Y,\V,J)$ were terminal, its unique infomorphism
    $(f,g)\colon\mathbb{U}_{\U}\to\mathbb{T}$ would satisfy
    $(f(*),v)\in J$ for every $v\in\V$. Consequently every function
    $g'\colon\V\to\U$ would give an infomorphism $(f,g')$.
    Since $\V$ is nonempty, two distinct constant functions contradict
    uniqueness.
\end{proof}

In $\mathbf{Info}$, the terminal context
$(\{*\},\varnothing,\varnothing)$ has unique incoming component maps
and a vacuous incidence law. A complete lattice cannot be empty.
Even for monotone maps the preceding obstruction persists, since the
map from $\mathbf{1}$ and both constants are monotone.

If both components preserve arbitrary joins,
$(\mathbf{1},\mathbf{1},\mathbf{1}\times\mathbf{1})$ is terminal.
The object map is unique. Preservation of the empty join forces the
attribute map to take its sole argument to $\bot_{\U}$, which works
since $(A,\bot_{\U})\in I$ for every $A\in\X$.

\subsection{The quotient by equality of induced bonds}
\label{infoquotients:subsec:infomorphism-and-bond-generated-morphisms}

Fix $\mathbb{K}=(\X,\U,I)$ and $\mathbb{L}=(\Y,\V,J)$.
We compare parallel arrows by their induced incidences.

\begin{definition}[Bond-equivalent infomorphisms]
    \label{infoquotients:def:bond-equivalence}
    For infomorphisms $\mathbb{K}\to\mathbb{L}$ write
    $(f,g)\sim_{\mathrm{B}}(f^{\prime},g^{\prime})$ when
    $R_{f,g}=R_{f^{\prime},g^{\prime}}$.
\end{definition}

A bond is determined by either its rows or its columns. Applying the
Galois identities to the generators in
\eqref{bondinfos:eq:infomorphism-induced-bond-galois-closure} gives
\begin{equation}\label{infoquotients:eq:bond-equivalence-normalized-components}
    R_{f,g}=R_{f^{\prime},g^{\prime}}
    \iff c_{J}f=c_{J}f^{\prime}
    \iff d_{I}g=d_{I}g^{\prime}.
\end{equation}
In particular, $f$ determines $d_{I}g$, although it need not determine $g$.

Since $\mathbb{E}$ is a functor, $\sim_{\mathrm{B}}$ is its kernel
congruence. The canonical representatives make $\mathbb{E}$ surjective
on hom-sets, and it is the identity on objects. Hence
\begin{equation}
    \mathbf{LTInfo}/{\sim_{\mathrm{B}}}
    \cong\mathbf{LTBond}.
    \label{infoquotients:eq:inf-bond-quotient}
\end{equation}
The quotient retains the original objects, with composition
$[\beta]\circ[\alpha]=[\beta\circ\alpha]$. Its quotient functor $q$
satisfies $\mathbb{E}=\overline{\mathbb{E}}q$, where
$\overline{\mathbb{E}}([(f,g)])=R_{f,g}$ is the displayed isomorphism.
Every functor identifying bond-equivalent arrows factors uniquely through
$q$, by sending each class to the value at any representative.

By \Cref{bondinfos:cor:normalized-infomorphisms-bonds}, the unique
normalized pair in $[(f,g)]$ is
$(\widehat{f},\widehat{g})=(c_{J}f,d_{I}g)$. Idempotence and
\Cref{powerfunctors:lem:closure-invariance} give
\begin{equation}
    \label{eq:normalized-closure}
    c_{J}\widehat{f}=\widehat{f}=\widehat{f} c_{I},\qquad
    d_{I}\widehat{g}=\widehat{g}=\widehat{g} d_{J}.
\end{equation}
Normalized pairs are closed under ordinary composition, because their
components have closed images. The displayed identities make
$(c_{I},d_{I})$ their identity on $(\X,\U,I)$. Uniqueness of normalized
representatives identifies this category with the quotient. Composites
represent composite classes, and
$[(\id_{\X},\id_{\U})]=[(c_{I},d_{I})]$. Since closure pairs need not
be raw identity pairs, this is generally not a subcategory of
$\mathbf{LTInfo}$ with its original identities.

\subsection{Bonds and concept contexts}
\label{infoquotients:subsec:bond-concept-equivalence}

The companion's concept-context functor identifies the same parallel
infomorphisms. For $\mathbb{K}=(\X,\U,I)$, its concept context is
\begin{equation}
    \label{eq:concept-context}
    P\mathbb{K}=
    \bigl(\Fix(c_{I}),\Fix(d_{I}),
    I\cap(\Fix(c_{I})\times\Fix(d_{I}))\bigr).
\end{equation}
The fixed-point lattices have inherited order and joins given by closing
ambient joins. The restricted Galois maps are inverse, so both closures
are identities. Let $\mathbf{LTInfoCon}$ and $\mathbf{LTBondCon}$ be the
full subcategories on these contexts, with infomorphisms and bonds,
respectively. The concept-context functor acts by
\begin{equation}
    \label{eq:concept-context-map}
    P(f,g)=\bigl((c_{J}f)|_{\Fix(c_{I})},
    (d_{I}g)|_{\Fix(d_{J})}\bigr),
\end{equation}
with codomains $\Fix(c_{J})$ and $\Fix(d_{I})$. By
\externalcref{characterizations:prop:concept-kernel-congruence}, equality
on closed inputs extends to all inputs by closure invariance.
Thus \eqref{infoquotients:eq:bond-equivalence-normalized-components} gives
\begin{equation}\label{infoquotients:eq:common-kernel-congruence}
    P(f,g)=P(f^{\prime},g^{\prime})
    \iff R_{f,g}=R_{f^{\prime},g^{\prime}}.
\end{equation}
We can therefore apply the companion's quotient equivalence.

\begin{corollary}[Bonds and concept contexts]
    \label{infoquotients:cor:bond-concept-equivalence}
    There is an adjoint equivalence
    \begin{equation}
        \label{eq:quotient-equivalence}
        \mathbf{LTBond}
        \cong\mathbf{LTInfo}/{\sim_{\mathrm{B}}}
        \simeq\mathbf{LTInfoCon}.
    \end{equation}
    On concept contexts, the induced-bond functor restricts to an
    isomorphism
    \begin{equation}\label{infoquotients:eq:concept-bond-isomorphism}
        \mathbf{LTInfoCon}\cong\mathbf{LTBondCon}.
    \end{equation}
\end{corollary}
\begin{proof}
    Equation~\eqref{infoquotients:eq:common-kernel-congruence} identifies
    our quotient with that in
    \externalcref{characterizations:thm:concept-quotient-adjoint-equivalence}.
    Transport that adjoint equivalence along the isomorphism
    \eqref{infoquotients:eq:inf-bond-quotient}.
    On concept contexts every infomorphism is normalized, so the hom-set
    bijection of
    Corollary~\ref{bondinfos:cor:normalized-infomorphisms-bonds}, together
    with the unchanged objects, gives the restricted isomorphism.
\end{proof}

Concretely, the equivalence sends $\mathbb{K}$ to $P\mathbb{K}$ and $R$ to
\begin{equation}
    \label{eq:concept-representative}
    \bigl((G_{J}\Phi_{R})|_{\Fix(c_{I})},
    (F_{I}\Psi_{R})|_{\Fix(d_{J})}\bigr).
\end{equation}
As in \cite[after Theorem~4.7]{collection:characterizations}, on
concept contexts the incidence law is $f\dashv r$ with $r=G_{I}gF_{J}$.
Conversely, a join-preserving $f$ has a unique right adjoint $r$,
which recovers $g=F_{I}rG_{J}$. The order contexts
$(L,L^{\mathrm{op}},\le)$ realize all complete lattices.
This recovers $\mathbf{LTBond}\simeq\mathbf{Sup}$ by normalization,
with
\begin{equation}
    \label{eq:concept-hom-bijection}
    \operatorname{Hom}_{\mathbf{LTBond}}(\mathbb{K},\mathbb{L})
    \cong\operatorname{Hom}_{\mathbf{LTInfoCon}}(P\mathbb{K},P\mathbb{L}).
\end{equation}
The quotient retains all original contexts, whereas $P$ replaces their
carriers by closed elements. Distinct contexts can have the same concept
context
(\externalcref{characterizations:ex:concept-inclusion-no-adjunction}),
so this equivalence functor need not be an isomorphism. The strict
isomorphism \eqref{infoquotients:eq:concept-bond-isomorphism} applies after
restriction to concept contexts.

\section{Transposition and duality}\label{sec:transposition-and-duality}

Exchanging the object and attribute lattices acts on contexts, functional
infomorphisms, and bonds. We compute this action on the carriers and then
use it to describe dual bonds.

\subsection{Transposed contexts}\label{dualbonds:sec:transpose}

Exchanging the coordinates preserves the Galois-ideal axioms and retains
both carrier orders.

\begin{definition}[Transposed context]
    \label{dualbonds:def:transposed-context}
    The transpose of $\mathbb{K}=(\X,\U,I)$ is
    $\mathbb{K}^{\intercal}=(\U,\X,I^{\intercal})$, where
    $(u,A)\in I^{\intercal}$ if and only if $(A,u)\in I$.
\end{definition}

Transposition exchanges the two derivation operators.

\begin{proposition}[Transposed derivations and double transposition]
    \label{dualbonds:prop:transpose-context}
    \label{dualbonds:thm:double-transpose}
    \label{dualbonds:rem:concept-order-reversal}
    The transpose is a lattice-theoretic context, with
    \begin{align}
        F_{I^{\intercal}} & =G_{I}, & G_{I^{\intercal}} & =F_{I},
        \label{dualbonds:eq:transpose-galois-maps}                \\
        c_{I^{\intercal}} & =d_{I}, & d_{I^{\intercal}} & =c_{I}.
        \label{dualbonds:eq:transpose-closures}
    \end{align}
    Moreover, $(\mathbb{K}^{\intercal})^{\intercal}=\mathbb{K}$ and
    $(A,u)\mapsto(u,A)$ induces
    $\mathcal{C}_{I^{\intercal}}\cong\mathcal{C}_{I}^{\mathrm{op}}$.
\end{proposition}
\begin{proof}
    Converse exchanges the join rules and preserves downward closure.
    Rows become columns, so their joins give the displayed maps and
    closures. Exchanging coordinates twice restores the original context.
    On concepts the exchange reverses the extent order.
\end{proof}

The same coordinate exchange acts contravariantly on morphisms.

\subsection{Self-duality}\label{dualbonds:sec:self-duality}

The classical component swap is described in
\cite[Proposition~128]{verified:ganter-wille-2024-fca}. For bonds,
converse exchanges the row and column composition formulas.

\begin{theorem}[Strict self-duality of infomorphisms and bonds]
    \label{dualbonds:prop:transpose-infomorphism}
    \label{dualbonds:thm:ltinfo-self-dual}
    \label{dualbonds:prop:transpose-bond}
    \label{dualbonds:thm:ltbond-self-dual}
    Transposition defines isomorphisms
    \begin{equation}
        \label{eq:transpose-isomorphisms}
        \mathbf{LTInfo}^{\mathrm{op}}\cong\mathbf{LTInfo},
        \qquad
        \mathbf{LTBond}^{\mathrm{op}}\cong\mathbf{LTBond},
    \end{equation}
    each with square equal to the identity functor. On arrows it sends
    $(f,g)\colon\mathbb{K}\to\mathbb{L}$ to
    $(g,f)\colon\mathbb{L}^{\intercal}\to\mathbb{K}^{\intercal}$,
    and $R\colon\mathbb{K}\to\mathbb{L}$ to
    $R^{\intercal}\colon\mathbb{L}^{\intercal}\to\mathbb{K}^{\intercal}$.
\end{theorem}
\begin{proof}
    The transposed infomorphism law is
    $(v,f(A))\in J^{\intercal}\iff(g(v),A)\in I^{\intercal}$,
    exactly the original incidence law. Component swap preserves
    identities and gives
    $((h,p)\circ(f,g))^{\intercal}=(gp,hf)
        =(f,g)^{\intercal}\circ(h,p)^{\intercal}$.

    For bonds, \Cref{dualbonds:prop:transpose-context} applied to the
    three incidences exchanges the row and column conditions. Thus
    $R^{\intercal}$ is a bond and incidence identities transpose to
    incidence identities. For composable $R,Q$ with middle incidence
    $J$, the column formula in
    \eqref{categories:eq:equiv-notions-composition} gives
    \begin{equation}\label{dualbonds:eq:transpose-composition-incidence}
        \begin{aligned}
            (w,A)\in(Q\circ R)^{\intercal}
             & \iff(A,F_{J}\Psi_{Q}(w))\in R             \\
             & \iff(F_{J}\Psi_{Q}(w),A)\in R^{\intercal}
            \iff(w,A)\in R^{\intercal}\circ Q^{\intercal},
        \end{aligned}
    \end{equation}
    using $G_{J^{\intercal}}=F_{J}$ and
    $\Phi_{Q^{\intercal}}=\Psi_{Q}$. Double transposition fixes the
    contexts, component maps, and relations, proving both involutions.
\end{proof}

Transposing only the target gives relations between object lattices.

\subsection{Dual bonds}\label{dualbonds:sec:dual-bonds}

Let $\mathbb{K}=(\X,\U,I)$ and $\mathbb{L}=(\Y,\V,J)$.
Classical dual bonds are bonds into the dual target context
\cite[before Definition~64]{verified:ganter-wille-2024-fca}.
On lattice carriers they have the following closure description.

\begin{definition}[Dual bond]\label{dualbonds:def:dual-bond}
    A dual bond between $\mathbb{K}$ and $\mathbb{L}$ is a Galois ideal
    $R\subseteq\X\times\Y$ satisfying
    \begin{equation}\label{dualbonds:eq:dual-bond-closures}
        c_{J}\Phi_{R}=\Phi_{R},\qquad c_{I}\Psi_{R}=\Psi_{R}.
    \end{equation}
    Write $\DBond(\mathbb{K},\mathbb{L})$ for these relations, ordered by
    inclusion.
\end{definition}

\begin{proposition}[Dual bonds and transposed targets]
    \label{dualbonds:prop:dual-bond-as-bond}
    \label{dualbonds:cor:dual-bond-symmetry}
    For $R\subseteq\X\times\Y$, the following are equivalent:
    $R$ is a dual bond between $\mathbb{K},\mathbb{L}$;
    $R$ is a bond $\mathbb{K}\to\mathbb{L}^{\intercal}$;
    $R^{\intercal}$ is a bond $\mathbb{L}\to\mathbb{K}^{\intercal}$.
    Consequently, converse gives an order isomorphism
    $\DBond(\mathbb{K},\mathbb{L})\cong\DBond(\mathbb{L},\mathbb{K})$,
    inverse to itself.
\end{proposition}
\begin{proof}
    By \Cref{dualbonds:prop:transpose-context}, $d_{J^{\intercal}}=c_{J}$,
    so the bond conditions for $\mathbb{K}\to\mathbb{L}^{\intercal}$ are
    precisely \eqref{dualbonds:eq:dual-bond-closures}. Converse gives the
    third condition and preserves inclusion, with double converse equal
    to the original relation.
\end{proof}

Thus $\DBond(\mathbb{K},\mathbb{L})
    =\mathbf{LTBond}(\mathbb{K},\mathbb{L}^{\intercal})$.
For successive dual bonds $\mathbb{K}$--$\mathbb{L}$ and
$\mathbb{L}$--$\mathbb{M}$, the corresponding arrows have middle objects
$\mathbb{L}^{\intercal}$ and $\mathbb{L}$. Ordinary bond composition
therefore applies only when these objects agree.

\section{Subcontexts and image factorizations}
\label{sec:subcontexts-and-images}

In $\mathbf{Sup}$, monomorphisms and epimorphisms are injective and
surjective maps, respectively, and every morphism factors through its
image \cite[Proposition~2.2 and the following paragraph]
{verified:rump-2016-projective-quantales}. The compatible relations
of Jipsen and Moshier are precisely classical bonds
\cite[Lemma~16]{quantaloids:tull-2020-monoidal-categories-fca}.
Jipsen gives the closure criteria for monics and epics
and the resulting isomorphism test \cite[Lemma~2]{jipsen-contexts}.
Jipsen and Moshier observed that the same relation can serve as both
factors \cite[slide~9]{jipsen-moshier-contexts-2012}. Moshier exhibits
the intermediate polarity and proves the closure criteria and
balancedness \cite[Lemmas~2.12--2.13 and Figure~2]{moshier-polarities}.

On lattice carriers, classical closed sets are principal by
\Cref{powerfunctors:lem:principal-derivations}, so we can test their
generators. We construct the image inside the target, prove the unique
diagonal property and determine which restrictions of the target
admit a factorization.

\subsection{Monics, epics, and isomorphisms}
\label{sec:subcontexts-monics}

Let $R\colon\mathbb{K}=(\X,\U,I)\to\mathbb{H}=(\Y,\V,J)$ be a bond.
Write $c_{I}=G_{I}F_{I}$ and $d_{J}=F_{J}G_{J}$. The kernel of a map
$h\colon S\to T$ is $\{(a,b)\in S\times S\mid h(a)=h(b)\}$.
Transposition exchanges monicity and epicity, since it reverses
composition and is involutive
(\Cref{dualbonds:thm:ltbond-self-dual}). We prove the monic criteria and
obtain the epic criteria by this duality.

\begin{theorem}[Kernel criteria for monicity and epicity]
    \label{thm:subcontexts:monic-kernel-characterization}
    The bond $R$ is monic if and only if
    \begin{equation}
        \label{eq:subcontexts-monic-kernel-characterization}
        \Phi_{R}(A)=\Phi_{R}(B)\iff F_{I}(A)=F_{I}(B)
        \qquad(A,B\in\X).
    \end{equation}
    Dually, it is epic if and only if
    \begin{equation}
        \label{eq:subcontexts-epic-kernels}
        \Psi_{R}(v)=\Psi_{R}(w)\iff G_{J}(v)=G_{J}(w)
        \qquad(v,w\in\V).
    \end{equation}
\end{theorem}

\begin{proof}
    Equality under $F_{I}$ implies equality under $\Phi_{R}$ for any
    bond, by $\Phi_{R}c_{I}=\Phi_{R}$.

    Now assume that $R$ is monic and that $\Phi_{R}(A)=\Phi_{R}(B)$. Let
    $\mathsf{2}=\{\bot<\top\}$ and let
    $\mathbb{D}=(\mathsf{2},\mathsf{2}^{\mathrm{op}},\le)$ be its canonical
    context, where the incidence compares the underlying elements in
    $\mathsf{2}$. Its induced maps are the identity on underlying sets,
    so both closure operators are identities. For $E\in\{A,B\}$, put
    \begin{equation}
        \label{eq:subcontexts-two-element-probe}
        Q_{E}=\bigl(\{\bot\}\times\U\bigr)\cup
        \bigl(\{\top\}\times{\downarrow}F_{I}(E)\bigr).
    \end{equation}
    The columns are $\mathsf{2}$ for $u\le F_{I}(E)$ and
    $\{\bot\}$ otherwise. All fibers are principal ideals, so $Q_{E}$
    is a Galois ideal. Both row generators $\top_{\U}=F_{I}(\bot_{\X})$
    and $F_{I}(E)$ are closed, as is every object of $\mathbb{D}$.
    Hence $Q_{E}$ is a bond, with
    $Q_{A}=Q_{B}\iff F_{I}(A)=F_{I}(B)$. Composition and absorption give
    \begin{equation}
        \label{eq:subcontexts-probe-composite-top}
        \Phi_{R\circ Q_{E}}(\top)=\Phi_{R}(E),\qquad
        \Phi_{R\circ Q_{E}}(\bot)=\top_{\V}.
    \end{equation}
    Thus $\Phi_{R}(A)=\Phi_{R}(B)$ implies equality of the two
    composites. Monicity cancels $R$, giving $F_{I}(A)=F_{I}(B)$.

    For sufficiency, assume the first kernel condition. Let $Q_{1}$ and
    $Q_{2}$ be bonds from $(\Z,\W,L)$ to $(\X,\U,I)$ with
    $R\circ Q_{1}=R\circ Q_{2}$. The composite-operator formula in
    Corollary~\ref{categories:cor:galois-connection-composition-phi-and-psi}
    gives equality of $\Phi_{R}G_{I}\Phi_{Q_{1}}$ and
    $\Phi_{R}G_{I}\Phi_{Q_{2}}$. Applying the kernel condition at each
    $C\in\Z$ yields
    \begin{equation}
        \label{eq:subcontexts-characterization-generators}
        F_{I}G_{I}\Phi_{Q_{1}}(C)=F_{I}G_{I}\Phi_{Q_{2}}(C).
    \end{equation}
    Closedness of the row generators gives
    $\Phi_{Q_{1}}(C)=\Phi_{Q_{2}}(C)$ for every $C\in\Z$.
    Hence $Q_{1}=Q_{2}$ and $R$ is monic.

    The epic criterion is the monic criterion for $R^{\intercal}$,
    since $\Phi_{R^{\intercal}}=\Psi_{R}$ and $F_{J^{\intercal}}=G_{J}$.
\end{proof}

The same criteria can be expressed as equalities of closure operators.

\begin{corollary}[Closure criteria for monicity and epicity]
    \label{cor:subcontexts:monic-source-closure}
    The bond $R$ is monic if and only if $\Psi_{R}\Phi_{R}=c_{I}$,
    and epic if and only if $\Phi_{R}\Psi_{R}=d_{J}$.
\end{corollary}

\begin{proof}
    If $R$ is monic, the identity
    $\Phi_{R}\Psi_{R}\Phi_{R}(A)=\Phi_{R}(A)$ and the kernel criterion
    give $F_{I}\Psi_{R}\Phi_{R}(A)=F_{I}(A)$. The value
    $\Psi_{R}\Phi_{R}(A)$ is source-closed, so applying $G_{I}$ yields
    $\Psi_{R}\Phi_{R}(A)=c_{I}(A)$. Conversely, if this closure
    identity holds, then
    \begin{equation}
        \label{eq:subcontexts-monic-closure-kernels}
        \begin{aligned}
            \Phi_{R}(A)=\Phi_{R}(B)
             & \iff \Psi_{R}\Phi_{R}(A)=\Psi_{R}\Phi_{R}(B) \\
             & \iff c_{I}(A)=c_{I}(B)
            \iff F_{I}(A)=F_{I}(B).
        \end{aligned}
    \end{equation}
    The theorem gives monicity. Apply this argument to $R^{\intercal}$
    for the epic criterion, using
    $\Psi_{R^{\intercal}}\Phi_{R^{\intercal}}=\Phi_{R}\Psi_{R}$ and
    $c_{J^{\intercal}}=d_{J}$.
\end{proof}

A bond that is both monic and epic is called a \emph{bimorphism}.
The two closure identities give equivalent descriptions of a candidate
inverse relation.

\begin{lemma}[The inverse incidence bond]
    \label{lem:subcontexts:inverse-incidence}
    Let $R\colon(\X,\U,I)\to(\Y,\V,J)$ be a bimorphism and put
    \begin{equation}
        \label{eq:subcontexts-inverse-incidence-definition}
        S=\{(C,u)\in\Y\times\U\mid(C,\Phi_{R}G_{I}(u))\in J\}.
    \end{equation}
    Then, for $C\in\Y$ and $u\in\U$,
    \begin{equation}
        \label{eq:subcontexts-inverse-incidence-equivalence}
        \begin{aligned}
            (C,u)\in S
             & \iff \Phi_{R}G_{I}(u)\le F_{J}(C) \\
             & \iff C\le G_{J}\Phi_{R}G_{I}(u)   \\
             & \iff (\Psi_{R}F_{J}(C),u)\in I
            \iff u\le F_{I}\Psi_{R}F_{J}(C).
        \end{aligned}
    \end{equation}
    The relation $S$ is a bond in the reverse direction, with
    $\Phi_{S}=F_{I}\Psi_{R}F_{J}$ and
    $\Psi_{S}=G_{J}\Phi_{R}G_{I}$.
\end{lemma}

\begin{proof}
    Only the equivalence between the two principal-fiber descriptions
    needs verification. If $\Phi_{R}G_{I}(u)\le F_{J}(C)$, then the
    monic closure identity gives
    \begin{equation}
        \label{eq:subcontexts-inverse-incidence-forward}
        \Psi_{R}F_{J}(C)\le\Psi_{R}\Phi_{R}G_{I}(u)=G_{I}(u).
    \end{equation}
    Conversely, $\Psi_{R}F_{J}(C)\le G_{I}(u)$ and the epic closure
    identity give
    \begin{equation}
        \label{eq:subcontexts-inverse-incidence-reverse}
        \Phi_{R}G_{I}(u)\le\Phi_{R}\Psi_{R}F_{J}(C)=F_{J}(C).
    \end{equation}
    These equivalences define an antitone Galois connection with the
    stated generators, so $S$ is a Galois ideal. The generators lie in
    the images of $F_{I}$ and $G_{J}$, respectively, giving both bond
    closure conditions.
\end{proof}

The inverse identities now show that the category of lattice-theoretic
contexts and bonds is \emph{balanced}: every bimorphism is an isomorphism.

\begin{theorem}[Balancedness of the bond category]
    \label{thm:subcontexts:balanced-bond-category}
    Every bond $R\colon(\X,\U,I)\to(\Y,\V,J)$ that is both monic and
    epic is an isomorphism.
\end{theorem}

\begin{proof}
    Take the bond $S$ of Lemma~\ref{lem:subcontexts:inverse-incidence}.
    Source-closed columns give $G_{I}\Phi_{S}=\Psi_{R}F_{J}$, so the
    composite-operator formula yields
    \begin{equation}
        \label{eq:subcontexts-inverse-target-identity}
        \Phi_{R\circ S}=\Phi_{R}G_{I}\Phi_{S}
        =\Phi_{R}\Psi_{R}F_{J}=F_{J}G_{J}F_{J}=F_{J}.
    \end{equation}
    Thus $R\circ S=J$. For the other composite, target-closed rows
    and the monic closure identity give
    \begin{equation}
        \label{eq:subcontexts-inverse-source-identity}
        \Phi_{S\circ R}=\Phi_{S}G_{J}\Phi_{R}
        =F_{I}\Psi_{R}\Phi_{R}=F_{I}G_{I}F_{I}=F_{I}.
    \end{equation}
    Hence $S\circ R=I$.
\end{proof}

Isomorphisms are therefore described by imposing both cancellation
criteria.

\begin{corollary}[Isomorphisms, kernels, and closures]
    \label{cor:subcontexts:isomorphism-kernels}
    For a bond $R$, the following conditions are equivalent:
    $R$ is an isomorphism; both kernel equivalences in
    Theorem~\ref{thm:subcontexts:monic-kernel-characterization} hold;
    and both identities $\Psi_{R}\Phi_{R}=c_{I}$ and
    $\Phi_{R}\Psi_{R}=d_{J}$ hold.
\end{corollary}

\begin{proof}
    The kernel and closure criteria identify the last two conditions
    with monicity and epicity together. Every isomorphism has both
    properties, and the converse is the balancedness theorem.
\end{proof}

We apply these criteria to restriction bonds and image factors.

\subsection{Restricted contexts and their incidence bonds}
\label{sec:subcontexts-restrictions}

For classical subcontexts, see
\cite[Definition~50 and Propositions~36--38]{verified:ganter-wille-2024-fca}.
For polarities, Moshier observes that restricting the objects gives a
monomorphism and restricting the attributes gives an epimorphism
\cite[Section~5, p.~17]{moshier-polarities}. On lattice carriers we
must also check that the restricted incidence is a Galois ideal in the
inherited orders.

Let $\mathbb{K}=(\X,\U,I)$, let $\M\subseteq\X$ and $\mathcal{N}\subseteq\U$ be
complete lattices in the inherited orders, and put
\begin{equation}
    \label{eq:subcontexts-restrictions}
    I_{\M}=I\cap(\M\times\U),\qquad
    I_{\mathcal{N}}=I\cap(\X\times\mathcal{N}).
\end{equation}
These one-sided restrictions need not inherit ambient joins or meets.

\begin{proposition}[Monic and epic restriction bonds]
    \label{prop:subcontexts:object-restriction-bond}
    If $\mathbb{K}_{\M}=(\M,\U,I_{\M})$ is a context, its incidence
    is a monic bond $I_{\M}\colon\mathbb{K}_{\M}\to\mathbb{K}$.
    For every bond $Q\colon\mathbb{H}\to\mathbb{K}_{\M}$,
    $I_{\M}\circ Q=Q$ as underlying relations.
    Dually, if $\mathbb{K}_{\mathcal{N}}=(\X,\mathcal{N},I_{\mathcal{N}})$
    is a context, its incidence is an epic bond
    $I_{\mathcal{N}}\colon\mathbb{K}\to\mathbb{K}_{\mathcal{N}}$,
    and $P\circ I_{\mathcal{N}}=P$ as underlying relations for every bond
    $P\colon\mathbb{K}_{\mathcal{N}}\to\mathbb{H}$.
\end{proposition}

\begin{proof}
    The Galois ideal $I_{\M}$ has row and column generators $F_{I}(A)$ and
    $G_{I_{\M}}(u)$, respectively. They are closed by $F_{I}G_{I}F_{I}=F_{I}$
    and $G_{I_{\M}}F_{I_{\M}}G_{I_{\M}}=G_{I_{\M}}$, so $I_{\M}$ is a bond.

    As a bond from $\mathbb{K}_{\M}$ to itself, $I_{\M}$ is the identity
    by Proposition~\ref{categories:prop:identity-bonds}.
    Viewing $I_{\M}$ as a bond into $\mathbb{K}$ leaves both underlying
    relations and the intermediate context $\mathbb{K}_{\M}$ unchanged
    in the composition formula \eqref{categories:eq:composition-bonds}.
    Hence $I_{\M}\circ Q=Q$ as underlying relations.
    If $I_{\M}\circ Q_{1}=I_{\M}\circ Q_{2}$ for parallel bonds
    $Q_{1},Q_{2}$, then their underlying relations coincide, so
    $Q_{1}=Q_{2}$. This proves monicity.

    For the attribute-side assertions, apply the same argument to
    $\mathbb{K}^{\intercal}$ with object carrier $\mathcal{N}$ and transpose.
\end{proof}

The context assumption itself has a single join criterion.

\begin{lemma}[Join criterion for a restricted context]
    \label{lem:subcontexts:restriction-join-criterion}
    The relation $I_{\M}$ is a Galois ideal if and only if, for every
    subset $S\subseteq\M$,
    \begin{equation}
        \label{eq:subcontexts-restriction-join-criterion}
        F_{I}\Bigl(\bigvee\nolimits^{\M}S\Bigr)
        =F_{I}\Bigl(\bigvee\nolimits^{\X}S\Bigr).
    \end{equation}
    The condition includes $S=\varnothing$.
\end{lemma}

\begin{proof}
    Downward closure and attribute join closure follow from $I$.
    For every $u\in\U$, membership of $(A,u)$ in $I$ for all $A\in S$
    is equivalent to $u\le F_{I}(\bigvee\nolimits^{\X}S)$.
    Thus the object join condition for $I_{\M}$ is equivalent to
    $F_{I}(\bigvee\nolimits^{\X}S)
        \le F_{I}(\bigvee\nolimits^{\M}S)$.
    The reverse inequality always holds: the inherited order gives
    $\bigvee\nolimits^{\X}S\le\bigvee\nolimits^{\M}S$, and $F_{I}$
    is antitone. Hence the object join condition is equivalent to
    the displayed equality, also when $S$ is empty.
\end{proof}

The criterion applies to ambient and closed-carrier sublattices.

\begin{proposition}[Ambient and closed-carrier subcontexts]
    \label{prop:subcontexts:object-sublattice-context}
    The object restriction $\mathbb{K}_{\M}$ is a context, with monic
    incidence bond, whenever $\M$ is a complete sublattice of either
    $\X$ or $\Fix(c_{I})$, where $c_{I}=G_{I}F_{I}$. In the latter case,
    for every family $(A_{t})_{t\in T}$ in $\M$,
    \begin{equation}
        \label{eq:subcontexts-closed-operations}
        \bigwedge\nolimits^{\M}_{t\in T}A_{t}
        =\bigwedge\nolimits^{\X}_{t\in T}A_{t},
        \qquad
        \bigvee\nolimits^{\M}_{t\in T}A_{t}
        =c_{I}\Bigl(\bigvee\nolimits^{\X}_{t\in T}A_{t}\Bigr).
    \end{equation}
    Dually, the attribute restriction $\mathbb{K}_{\mathcal{N}}$ is a context,
    with epic incidence bond, whenever $\mathcal{N}$ is a complete sublattice
    of either $\U$ or $\Fix(d_{I})$, where $d_{I}=F_{I}G_{I}$.
    Its operations in the latter case are the same formulas with
    $(\M,\X,c_{I},A_{t})$ replaced by $(\mathcal{N},\U,d_{I},u_{t})$.
    All sublattice and operation conditions include empty families.
\end{proposition}

\begin{proof}
    Ambient joins make the criterion immediate. On a complete
    sublattice of $\Fix(c_{I})$, the displayed operations and
    $F_{I}c_{I}=F_{I}$ give the criterion, also for empty families.
    Proposition~\ref{prop:subcontexts:object-restriction-bond} gives
    the monic bond, whose generators are $\Phi_{I_{\M}}=F_{I}|_{\M}$
    and, in the closed-carrier case,
    \begin{equation}
        \label{eq:subcontexts-closed-column-generator}
        \Psi_{I_{\M}}(u)=G_{I_{\M}}(u)
        =c_{I}\Bigl(\bigvee\nolimits^{\X}I_{\M}^{-1}(u)\Bigr).
    \end{equation}
    Transposition gives both attribute-side
    cases, their operation formulas, and the corresponding epic bonds;
    in particular, $\bot_{\M}=c_{I}(\bot_{\X})$,
    $\top_{\M}=\top_{\X}$, $\bot_{\mathcal{N}}=d_{I}(\bot_{\U})$, and
    $\top_{\mathcal{N}}=\top_{\U}$ in the closed-carrier case.
\end{proof}

The image of a bond will satisfy the join criterion even though it need
not be a complete sublattice of the ambient closed-extent lattice.

\subsection{Image factorizations and subobjects}
\label{sec:subcontexts-epi}

For a bond $R\colon(\X,\U,I)\to(\Y,\V,J)$, let
$\mathcal{E}_{I}=\Fix(c_{I})$ and give the image
$\M=\{G_{J}\Phi_{R}(A)\mid A\in\mathcal{E}_{I}\}$
the order inherited from $\Y$. Define
\begin{equation}
    \label{eq:subcontexts-image-maps}
    \begin{aligned}
        \phi\colon\mathcal{E}_{I}\to\M,\qquad
        \phi(A) & =G_{J}\Phi_{R}(A), \\
        \psi\colon\M\to\mathcal{E}_{I},\qquad
        \psi(B) & =\Psi_{R}F_{J}(B).
    \end{aligned}
\end{equation}
Both maps take closed values, by the context identities and the bond
conditions.

\begin{lemma}[Adjunction on the closed-extent image]
    \label{lem:subcontexts:image-adjunction}
    The maps $\phi$ and $\psi$ form a monotone Galois connection:
    \begin{equation}
        \label{eq:subcontexts-image-adjunction}
        \phi(A)\le B\iff A\le\psi(B)
        \qquad(A\in\mathcal{E}_{I},\ B\in\M).
    \end{equation}
    With its inherited order, $\M$ is a complete lattice, and $\phi$
    preserves all joins.
\end{lemma}

\begin{proof}
    In the closed-extent representation,
    Proposition~\ref{bondinfos:prop:bond-induced-concept-adjunction} gives
    $G_{J}\Phi_{R}\dashv\Psi_{R}F_{J}$ between
    $\mathcal{E}_{I}$ and $\Fix(c_{J})$. Restricting the target to
    its image gives the stated adjunction. The unrestricted left adjoint
    preserves all joins. For a family $(B_{t})_{t\in T}$ in $\M$,
    choose $A_{t}\in\mathcal{E}_{I}$ with $\phi(A_{t})=B_{t}$. Then
    \begin{equation}
        \label{eq:subcontexts-image-join}
        c_{J}\Bigl(\bigvee\nolimits^{\Y}_{t\in T}B_{t}\Bigr)
        =\bigvee\nolimits^{\Fix(c_{J})}_{t\in T}B_{t}
        =\phi\Bigl(\bigvee\nolimits^{\mathcal{E}_{I}}_{t\in T}A_{t}\Bigr)\in\M.
    \end{equation}
    This includes the empty family. Hence these are also the joins
    in $\M$. Meets are obtained as joins of the lower bounds in $\M$:
    \begin{equation}
        \label{eq:subcontexts-image-meet}
        \bigwedge\nolimits^{\M}_{t\in T}B_{t}
        =\bigvee\nolimits^{\M}
        \{D\in\M\mid D\le B_{t}\text{ for every }t\in T\}.
    \end{equation}
    Therefore $\M$ is complete, and the adjunction $\phi\dashv\psi$
    shows that $\phi\colon\mathcal{E}_{I}\to\M$ preserves all joins.
\end{proof}

The image is closed under joins in $\Fix(c_{J})$; its meets need not
agree with those of $\Fix(c_{J})$ or $\Y$. Set
$J_{\M}=J\cap(\M\times\V)$ and
$\mathbb{J}_{\M}=(\M,\V,J_{\M})$. We retain the relation $R$ and denote
it by $R_{\M}$ when its target is $\mathbb{J}_{\M}$.

\begin{lemma}[Epic factor on the image]
    \label{lem:subcontexts:epic-image-factor}
    The triple $\mathbb{J}_{\M}$ is a lattice-theoretic context, and
    $R_{\M}\colon(\X,\U,I)\to\mathbb{J}_{\M}$ is an epic bond.
\end{lemma}

\begin{proof}
    The join formula of Lemma~\ref{lem:subcontexts:image-adjunction}
    and $F_{J}c_{J}=F_{J}$ give the equality required by
    Lemma~\ref{lem:subcontexts:restriction-join-criterion}. Thus
    $\mathbb{J}_{\M}$ is a context, with generators
    \begin{equation}
        \label{eq:subcontexts-image-context-generators}
        \begin{aligned}
            F_{J_{\M}}(B) & =F_{J}(B)\qquad(B\in\M), \\
            G_{J_{\M}}(v) & =\bigvee\nolimits^{\M}
            \{D\in\M\mid D\le G_{J}(v)\}\qquad(v\in\V).
        \end{aligned}
    \end{equation}

    Fix $v\in\V$ and write $B=G_{J_{\M}}(v)=\phi(A)$ for
    $A\in\mathcal{E}_{I}$. Since $B\le G_{J}(v)$ and $\Phi_{R}(A)$
    is target-closed,
    $v\le F_{J}(B)=F_{J}G_{J}\Phi_{R}(A)=\Phi_{R}(A)$.
    Hence $A\le\Psi_{R}(v)$ and $B\le\phi(\Psi_{R}(v))$.
    Conversely, $\phi(\Psi_{R}(v))\in\M$ and extensivity gives
    $\phi(\Psi_{R}(v))\le G_{J}(v)$, so it lies below $B$. Thus
    \begin{equation}
        \label{eq:subcontexts-image-column-generator}
        G_{J_{\M}}(v)=G_{J}\Phi_{R}\Psi_{R}(v).
    \end{equation}

    The underlying Galois ideal and source columns of $R_{\M}$ are
    unchanged, and
    \begin{equation}
        \label{eq:subcontexts-image-factor-target-closure}
        F_{J_{\M}}G_{J_{\M}}=F_{J}G_{J}\Phi_{R}\Psi_{R}
        =\Phi_{R}\Psi_{R}.
    \end{equation}
    Applying this equality to $\Phi_{R}(A)$ proves row closedness.
    Hence $R_{\M}$ is a bond, and the same equality gives epicity by
    Corollary~\ref{cor:subcontexts:monic-source-closure}.
\end{proof}

The general object restriction bond supplies the monic factor.

\begin{theorem}[Epi--mono factorization of a bond]
    \label{thm:subcontexts:epi-mono-factorization}
    Every bond $R\colon(\X,\U,I)\to(\Y,\V,J)$ has a factorization
    \begin{equation}
        \label{eq:subcontexts-image-factorization}
        R=J_{\M}\circ R_{\M},
    \end{equation}
    where $R_{\M}\colon(\X,\U,I)\to\mathbb{J}_{\M}$ is epic and
    $J_{\M}\colon\mathbb{J}_{\M}\to(\Y,\V,J)$ is monic.
\end{theorem}

\begin{proof}
    Lemma~\ref{lem:subcontexts:epic-image-factor} supplies the image
    context and the epic factor. Proposition~%
    \ref{prop:subcontexts:object-restriction-bond} makes $J_{\M}$ a
    monic bond and gives $J_{\M}\circ R_{\M}=R$ as underlying relations.
    The endpoints agree, so the bonds are equal.
\end{proof}

For the bond $R$ in Table~\ref{categories:tab:three-element-composition},
source and target have $J=I$, every element is closed, and
$G_{J}(v)=2-v$. The object map $G_{J}\Phi_{R}$ takes $0,1,2$ to
$0,1,1$, respectively. Hence the
middle object lattice is $\{0<1\}$, with all three target attributes.
Its incidence is $B+v\le2$ for $B\in\{0,1\}$. The epic factor
identifies the two larger objects on closed extents, and the monic
factor includes $0,1$ into the target chain. In particular the empty
meet in the image is $1$, while the empty meet in the target is $2$.

Cancellation determines when either factor is invertible.

\begin{corollary}[Monic and epic image factorizations]
    \label{cor:subcontexts:monic-subcontext}
    If $R$ is monic, then $R_{\M}$ is an isomorphism from its source
    to the image context $\mathbb{J}_{\M}$. If $R$ is epic, then
    $J_{\M}$ is an isomorphism from the image context to the target.
\end{corollary}

\begin{proof}
    If $R$ is monic, then
    $R_{\M}\circ Q_{1}=R_{\M}\circ Q_{2}$ implies
    $R\circ Q_{1}=R\circ Q_{2}$ and hence $Q_{1}=Q_{2}$. Thus
    $R_{\M}$ is monic as well as epic, so it is invertible by
    Theorem~\ref{thm:subcontexts:balanced-bond-category}. Dually,
    right cancellation shows that $J_{\M}$ is epic when $R$ is epic;
    it is already monic, so the same theorem makes it invertible.
\end{proof}

The image comparison also gives uniqueness of the epi--mono
factorization.

\begin{theorem}[Uniqueness of the epi--mono factorization]
    \label{thm:subcontexts:factorization-uniqueness}
    Let $R\colon(\X,\U,I)\to(\Y,\V,J)$ be a bond, with canonical
    factorization $R=J_{\M}\circ R_{\M}$. Suppose that
    $R=Q\circ R'$ is another epi--mono factorization through
    $\mathbb{K}'=(\Z,\W,L)$, where
    $R'\colon(\X,\U,I)\to\mathbb{K}'$ is epic and
    $Q\colon\mathbb{K}'\to(\Y,\V,J)$ is monic. Then there is a unique
    bond $S\colon\mathbb{J}_{\M}\to\mathbb{K}'$ satisfying
    \begin{equation}
        \label{eq:subcontexts-factorization-comparison}
        R'=S\circ R_{\M}.
    \end{equation}
    This bond is an isomorphism and also satisfies $Q\circ S=J_{\M}$.
\end{theorem}

\begin{proof}
    Apply the canonical factorization to $Q$, writing
    $Q=J_{\Hc}\circ P$ through its image context
    $\mathbb{J}_{\Hc}=(\Hc,\V,J_{\Hc})$. Since $Q$ is monic,
    Corollary~\ref{cor:subcontexts:monic-subcontext} makes
    $P\colon\mathbb{K}'\to\mathbb{J}_{\Hc}$ an isomorphism.

    Since $R'$ is epic, \Cref{cor:subcontexts:monic-source-closure} gives
    $\Phi_{R'}\Psi_{R'}=F_{L}G_{L}$. For $v\in\V$, applying
    \eqref{eq:composite-generators} to $R=Q\circ R'$ gives
    \begin{equation}
        \label{eq:subcontexts-factorization-target-closure}
        \Phi_{R}\Psi_{R}(v)
        =\Phi_{Q}G_{L}\Phi_{R'}\Psi_{R'}F_{L}\Psi_{Q}(v)
        =\Phi_{Q}G_{L}F_{L}G_{L}F_{L}\Psi_{Q}(v)
        =\Phi_{Q}\Psi_{Q}(v).
    \end{equation}
    The last equality holds because the closure $G_{L}F_{L}$ fixes the
    closed extent $\Psi_{Q}(v)$.
    The image column formula in
    Lemma~\ref{lem:subcontexts:epic-image-factor} therefore gives
    \begin{equation}
        \label{eq:subcontexts-factorization-image-columns}
        G_{J_{\M}}(v)
        =G_{J}\Phi_{R}\Psi_{R}(v)
        =G_{J}\Phi_{Q}\Psi_{Q}(v)=G_{J_{\Hc}}(v).
    \end{equation}
    Every $B\in\M$ is closed in $(\Y,\V,J)$. Extensivity of the
    restricted context closure and the inclusion of its columns give
    \begin{equation}
        \label{eq:subcontexts-factorization-image-range}
        B\le G_{J_{\M}}F_{J}(B)\le G_{J}F_{J}(B)=B.
    \end{equation}
    Hence $\M$ is the image of $G_{J_{\M}}$, and likewise $\Hc$ is
    the image of $G_{J_{\Hc}}$. The column equality yields $\M=\Hc$
    as subsets of $\Y$. Both contexts use the inherited order and
    restricted incidence, so $\mathbb{J}_{\M}=\mathbb{J}_{\Hc}$.
    The two factorizations give
    $J_{\M}\circ R_{\M}=J_{\M}\circ P\circ R'$.
    Monicity of $J_{\M}$ yields $R_{\M}=P\circ R'$. Thus
    $S=P^{-1}$ is an isomorphism, and
    \begin{equation}
        \label{eq:subcontexts-factorization-triangles}
        S\circ R_{\M}=P^{-1}\circ R_{\M}=R',
        \qquad
        Q\circ S=J_{\M}\circ P\circ P^{-1}=J_{\M}.
    \end{equation}
    Since $R_{\M}$ is epic, $S$ is the unique bond with
    $S\circ R_{\M}=R'$.
\end{proof}

We apply Theorem~\ref{thm:subcontexts:factorization-uniqueness} to
Moshier's factorization \cite[pp.~11--12, Figure~2]{moshier-polarities}.
In his notation $\mathcal{A}=(\X,\U,I)$ and $\mathcal{B}=(\Y,\V,J)$,
so $(A^{-},A^{+})=(\X,\U)$ and $(B^{-},B^{+})=(\Y,\V)$. His middle
polarity $\operatorname{pol}(R)=(A^{-},B^{+},R)$ takes the objects
of the source and the attributes of the target. We denote it by
$\mathbb{P}_{R}=(\X,\V,R)$. It is a lattice-theoretic context since
$R$ is a Galois ideal. Moshier labels both diagonals in the lower
half of his figure by $R$. We write $e_{R}$ for the bond into
$\mathbb{P}_{R}$ and $m_{R}$ for the bond out of it.

The target intent closure for $e_{R}$ is $\Phi_{R}\Psi_{R}$ and the
source extent closure for $m_{R}$ is $\Psi_{R}\Phi_{R}$. The other
bond conditions come from $R$. Thus $e_{R}$ is epic and $m_{R}$ monic
by Corollary~\ref{cor:subcontexts:monic-source-closure}, and
$m_{R}\circ e_{R}=R$ since $\Phi_{R}\Psi_{R}\Phi_{R}=\Phi_{R}$.

To compare $\mathbb{J}_{\M}$ and $\mathbb{P}_{R}$, observe that they
share the attribute lattice $\V$ and, by
\eqref{eq:subcontexts-image-factor-target-closure}, the intent closure
$\Phi_{R}\Psi_{R}$. Thus the rows of either incidence remain closed
in the other context, while its columns are already closed in its own
context. Each incidence therefore gives a bond to the other context.

\Needspace{11\baselineskip}
The upper path factors $R$ through the image $\mathbb{J}_{\M}$ and
the lower path through Moshier's polarity $\mathbb{P}_{R}$. Each
vertical bond has the incidence of its source as its underlying relation,
so $S=J_{\M}\subseteq\M\times\V$ and $T=R\subseteq\X\times\V$.
\begin{equation}
    \label{eq:subcontexts-polarity-comparison}
    \begin{tikzcd}[row sep=small,column sep=large]
        & \mathbb{J}_{\M} \arrow[dr,"J_{\M}"] \arrow[dd,shift right,"S"']
        & \\
        (\X,\U,I) \arrow[ur,"R_{\M}"] \arrow[dr,"e_{R}"']
        & & (\Y,\V,J) \\
        & \mathbb{P}_{R} \arrow[ur,"m_{R}"'] \arrow[uu,shift right,"T"']
        &
    \end{tikzcd}
\end{equation}
The vertical bonds are inverse to each other, and $S$ makes both
triangles commute.
\begin{equation}
    \label{eq:subcontexts-polarity-triangles}
    \begin{aligned}
        T\circ S      & =\id_{\mathbb{J}_{\M}}, &
        S\circ T      & =\id_{\mathbb{P}_{R}},    \\
        S\circ R_{\M} & =e_{R},                 &
        m_{R}\circ S  & =J_{\M}.
    \end{aligned}
\end{equation}
For $T\circ S$, the relation underlying $T$ is the incidence of
$\mathbb{P}_{R}$. The calculation in the proof of
Proposition~\ref{categories:prop:identity-bonds} uses only this incidence
and the closed rows of $S$. It leaves the relation $J_{\M}$ unchanged,
now with both endpoints $\mathbb{J}_{\M}$. The other three composites
follow by the same calculation.
The last two equations identify $S$ as the unique comparison of
Theorem~\ref{thm:subcontexts:factorization-uniqueness}.

For the bond $R$ in Table~\ref{categories:tab:three-element-composition},
$\mathbb{P}_{R}$ has three objects and $\mathbb{J}_{\M}$ has only two.
The isomorphism in \eqref{eq:subcontexts-polarity-comparison} identifies
the two factorizations without a bijection between the object carriers.

The existence and uniqueness results also determine the lifting property.

\begin{proposition}[Orthogonal epi--mono factorization]
    \label{prop:subcontexts:orthogonal-factorization-system}
    \label{rem:subcontexts:orthogonal-factorization-system}
    The epimorphisms and monomorphisms in $\mathbf{LTBond}$ form an
    orthogonal factorization system. In particular, every commutative
    square of bonds with $e$ epic and
    $m$ monic has a unique diagonal $d$ making both triangles commute:
    \begin{equation}
        \label{eq:subcontexts-orthogonal-diagonal}
        \begin{tikzcd}[column sep=large,row sep=large]
            \mathbb{A} \arrow[r,"a"] \arrow[d,"e"']
            & \mathbb{C} \arrow[d,"m"] \\
            \mathbb{B} \arrow[r,"b"'] \arrow[ur,dashed,"d" description]
            & \mathbb{E}
        \end{tikzcd}
    \end{equation}
\end{proposition}

\begin{proof}
    Factor $a=m_{a}\circ e_{a}$ and $b=m_{b}\circ e_{b}$ by
    Theorem~\ref{thm:subcontexts:epi-mono-factorization}. Then
    $(m\circ m_{a})\circ e_{a}=m_{b}\circ(e_{b}\circ e)$ gives two
    epi--mono factorizations of the same bond. Comparing each with its
    canonical factorization by
    Theorem~\ref{thm:subcontexts:factorization-uniqueness} gives an
    isomorphism $S$ between their middle contexts such that
    \begin{equation}
        \label{eq:subcontexts-diagonal-comparison}
        S\circ e_{a}=e_{b}\circ e,\qquad
        m_{b}\circ S=m\circ m_{a}.
    \end{equation}
    Put $d=m_{a}\circ S^{-1}\circ e_{b}$. These identities give
    $d\circ e=a$ and $m\circ d=b$, and epicity of $e$ gives uniqueness.
    Conversely, if a bond is left orthogonal to every monomorphism,
    lifting against its own monic factor makes that factor a split
    epimorphism and hence an isomorphism; the bond is therefore epic.
    Dually, right orthogonality to every epimorphism implies monicity.
    Together with the factorization theorem, this proves the claim.
\end{proof}

Thus $J_{\M}$ represents the least subobject through
which $R$ factors. Indeed, if $R=m\circ q$ with $m$ monic, take
$e=R_{\M}$, $a=q$ and $b=J_{\M}$ in
\Cref{prop:subcontexts:orthogonal-factorization-system}. The diagonal gives
$m\circ d=J_{\M}$. For restrictions retaining all attributes we can
test this order directly on objects, even if they are not closed.
Write $c_{J}[\T]=\{c_{J}(B)\mid B\in\T\}$ for $\T\subseteq\Y$.

\begin{corollary}[Factorization through a target restriction]
    \label{cor:subcontexts:restriction-image}
    Let $R$ be a bond from $(\X,\U,I)$ to $(\Y,\V,J)$ with image
    $\M=\{G_{J}\Phi_{R}(A)\mid A\in\Fix(c_{I})\}$. Let $\T\subseteq\Y$
    be complete in the inherited order and suppose the restriction
    $\mathbb{J}_{\T}=(\T,\V,J_{\T})$ is a context. Then $R=J_{\T}\circ q$
    for some bond $q\colon(\X,\U,I)\to\mathbb{J}_{\T}$ if and only if
    $\M\subseteq c_{J}[\T]$. In this case $q$ is epic if and only if
    $\M=c_{J}[\T]$. Thus $\M$ is the least such $\T\subseteq\Fix(c_{J})$
    for which $R$ factors through $J_{\T}$.
\end{corollary}
\begin{proof}
    By \Cref{prop:subcontexts:object-restriction-bond},
    $J_{\T}\colon\mathbb{J}_{\T}\to(\Y,\V,J)$ is monic and $q$ must have
    the same underlying relation as $R$. Only row closure needs checking.
    Since $\Fix(d_{J_{\T}})=F_{J_{\T}}[\T]$, for each $A\in\X$ we seek
    a retained object $B\in\T$ whose intent is $\Phi_{R}(A)$.
    We can test this using the ambient closure, since
    $F_{J_{\T}}=F_{J}|_{\T}$. For all $A\in\X$ and $B\in\T$,
    \begin{equation}
        \label{eq:subcontexts-restriction-row}
        F_{J_{\T}}(B)=\Phi_{R}(A)\iff c_{J}(B)=G_{J}\Phi_{R}(A).
    \end{equation}
    Apply $G_{J}$ for the forward implication and $F_{J}$ for the
    converse, using $F_{J}c_{J}=F_{J}$ and $d_{J}\Phi_{R}=\Phi_{R}$.
    If $q$ exists, then $\Phi_{q}=\Phi_{R}$ and row closure gives
    $F_{J_{\T}}G_{J_{\T}}\Phi_{R}(A)=\Phi_{R}(A)$. Thus
    $B=G_{J_{\T}}\Phi_{R}(A)$ satisfies the left side of
    \eqref{eq:subcontexts-restriction-row}, so $\M\subseteq c_{J}[\T]$.
    Conversely, since $\Phi_{R}c_{I}=\Phi_{R}$, this inclusion gives
    for each $A\in\X$ some $B\in\T$ satisfying the right side. Thus
    each $\Phi_{R}(A)$ is closed in $\mathbb{J}_{\T}$, giving $q$.

    By \Cref{cor:subcontexts:monic-source-closure}, $q$ is epic exactly
    when $\Phi_{R}\Psi_{R}=F_{J_{\T}}G_{J_{\T}}$. If so, for $B\in\T$
    take $A=\Psi_{R}F_{J}(B)\in\Fix(c_{I})$. Then
    $\Phi_{R}(A)=F_{J_{\T}}G_{J_{\T}}F_{J}(B)=F_{J}(B)$, so
    $c_{J}(B)=G_{J}\Phi_{R}(A)\in\M$. Conversely, if $\M=c_{J}[\T]$,
    \eqref{eq:subcontexts-restriction-row} gives equal ranges for
    $\Phi_{R}$ and $F_{J_{\T}}$.
    These are the fixed sets of the two closures, so the closures agree.
    Finally, $c_{J}[\T]=\T$ for $\T\subseteq\Fix(c_{J})$, and
    \Cref{thm:subcontexts:epi-mono-factorization} realizes $\M$ itself.
\end{proof}

In Table~\ref{categories:tab:three-element-composition}, the images of
$R$ and $Q$ are $\{0,1\}$ and $\{0,2\}$, respectively, since the object
maps send $A$ to $2-\Phi_{R}(A)$ and $2-\Phi_{Q}(A)$.
Both restrictions are contexts by
\Cref{thm:subcontexts:epi-mono-factorization}. For $R$ the first factor
is epic when we retain $\{0,1\}$ and fails to be epic when we retain
the full chain. No factorization through the restriction to $\{0,2\}$
exists, since $1$ is missing and $c_{I}$ is the identity.

Closedness matters for literal containment. In the two-element example
after \Cref{bondinfos:prop:bond-induced-concept-adjunction}, the identity
bond has image $\{\top\}$. Restriction to $\{\bot\}$ still gives a
context, since the incidence is total. The identity factors through
this restriction with epic first factor because $c_{I}(\bot)=\top$.

More generally, let $(\Z,\V,L)$ be a context with
$(C,v)\in L\iff(e(C),v)\in J$ for a function $e\colon\Z\to\Y$.
Since $F_{L}(C)=F_{J}(e(C))$, the same proofs give a monic bond $L$
into $(\Y,\V,J)$ and both tests with $c_{J}[e[\Z]]$ in place of
$c_{J}[\T]$. Neither proof requires $e$ to be injective or monotone.

For the identity bond $R=J$ we obtain a test for deleting objects
without losing any closed intent. Since $\M=\Fix(c_{J})$, the identity
factors through $J_{\T}$ exactly when $c_{J}[\T]=\Fix(c_{J})$.
By \eqref{eq:subcontexts-restriction-row}, this says that every
ambient closed intent occurs as the row of a retained object.
Compare Shen, Tao, and Zhang's criterion for deleting objects of a
distributor while preserving the intent closure
\cite[Proposition~4.2.4]{verified:shen}. Here we assume that the
restriction is itself a lattice-theoretic context. For a general $R$
only the rows in the range of $\Phi_{R}$ need to occur.

For a general monic bond even the attribute lattices may differ.

\begin{corollary}[Factorization through a monic bond]
    \label{cor:subcontexts:monic-image}
    Let $R\colon(\X,\U,I)\to(\Y,\V,J)$ be a bond and
    $m\colon(\Z,\W,L)\to(\Y,\V,J)$ a monic bond. Write $\M$ and
    $\M_{m}$ for their respective images as in
    \Cref{thm:subcontexts:epi-mono-factorization}, so
    $\M_{m}=\{G_{J}\Phi_{m}(C)\mid C\in\Fix(c_{L})\}$.
    Then $R=m\circ q$ for some bond $q\colon(\X,\U,I)\to(\Z,\W,L)$
    if and only if
    $\M\subseteq\M_{m}$. In this case $q$ is epic if and only if
    $\M=\M_{m}$.
\end{corollary}
\begin{proof}
    By \Cref{cor:subcontexts:monic-subcontext},
    $m=J_{\M_{m}}\circ p$ with $p$ invertible. Thus $q\mapsto p\circ q$
    gives a bijection between factorizations of $R$ through $m$ and
    through $J_{\M_{m}}$. Since $p$ is invertible, $q$ is epic exactly
    when $p\circ q$ is. Apply
    \Cref{cor:subcontexts:restriction-image} with $\T=\M_{m}$,
    since $c_{J}[\M_{m}]=\M_{m}$.
\end{proof}

For a restriction $\mathbb{J}_{\T}=(\T,\V,J_{\T})$ as in
\Cref{cor:subcontexts:restriction-image}, the two tests agree.
Indeed, $F_{J_{\T}}c_{J_{\T}}=F_{J_{\T}}$ gives
\begin{equation}
    \label{eq:subcontexts-restriction-range}
    \M_{J_{\T}}
    =G_{J}F_{J_{\T}}[\Fix(c_{J_{\T}})]
    =G_{J}F_{J_{\T}}[\T]=c_{J}[\T].
\end{equation}

The equivalence with $\mathbf{Sup}$ described after
\Cref{infoquotients:cor:bond-concept-equivalence} sends $R$ and $m$
to join-preserving maps $f$ and $i$ on closed extents with ranges
$\M$ and $\M_{m}$, respectively. Since $i$ is injective, inclusion
of the ranges defines $g$ uniquely by $i\circ g=f$. For any family
$(x_{t})$,
$i(g(\bigvee_{t}x_{t}))=\bigvee_{t}f(x_{t})=i(\bigvee_{t}g(x_{t}))$,
so $g$ preserves arbitrary joins.

A classical construction of Kauer and Krupka
\cite[Section~3, (3) and Proposition~1]{kauer-krupka} takes selected
concepts as objects, retains all attributes and uses the intents as
rows to represent the join-closure of the selected concepts.
By \Cref{powerfunctors:lem:principal-derivations}, a closed extent
$B$ of $(\Y,\V,J)$ corresponds in the underlying classical context to
$(\mathord{\downarrow}B,\mathord{\downarrow}F_{J}(B))$.
Thus their row at this concept is precisely $J(B)$. Here the
restriction bond also specifies the embedding into the target.

\begin{corollary}[Subobjects on the target carriers]
    \label{cor:subcontexts:join-images}
    Fix $\mathbb{J}=(\Y,\V,J)$. For each monic bond $m$ into
    $\mathbb{J}$, let $\M_{m}$ be its image as in
    \Cref{cor:subcontexts:monic-image}. The assignment
    $[m]\mapsto\M_{m}$ is an order isomorphism from the subobject
    poset of $\mathbb{J}$ onto the families $\T\subseteq\Fix(c_{J})$
    closed under arbitrary joins in $\Fix(c_{J})$, including the
    empty join, ordered by inclusion. Its inverse sends $\T$ to
    $[J_{\T}]$, where $J_{\T}=J\cap(\T\times\V)$ as in
    \Cref{prop:subcontexts:object-restriction-bond}.
\end{corollary}
\begin{proof}
    Applying \Cref{lem:subcontexts:image-adjunction} to $m$ gives
    join closure in $\Fix(c_{J})$.
    By \Cref{cor:subcontexts:monic-image}, one monic factors through
    another exactly when their images are ordered by inclusion.
    Mutual factorizations are inverse by monicity, so equal images
    correspond exactly to equal subobjects.

    Conversely, let $\T$ be such a subset. It is complete in the
    inherited order, with meets given by joins of lower bounds in $\T$.
    For $D\subseteq\T$ we have
    $\bigvee^{\T}D=c_{J}(\bigvee^{\Y}D)$. Since $F_{J}c_{J}=F_{J}$,
    Lemma~\ref{lem:subcontexts:restriction-join-criterion} makes
    $\mathbb{J}_{\T}$ a context. Its restriction bond is monic by
    \Cref{prop:subcontexts:object-restriction-bond}. Its image is
    $c_{J}[\T]=\T$ by \eqref{eq:subcontexts-restriction-range}.
\end{proof}

The distinction between restricting points and restricting closed
extents already appears for the polarity $(X,X,{\ne})$ considered by
Moshier \cite[Section~5]{moshier-polarities}. Take $X=\{1,2\}$.
After restricting the objects to $A\subseteq X$, a subset $D$ of $A$
has intent $X\setminus D$ and double derivation $A\cap D=D$.
Thus a point restriction has one, two or four extents.

In $\Pow(X,X,{\ne})$ the extent closure is the identity on
$\mathcal{P}(X)$. The family $\{\varnothing,\{1\},X\}$ is closed under
arbitrary unions, so \Cref{cor:subcontexts:join-images} realizes it
by restricting the object lattice and keeping $\mathcal{P}(X)$ as
the attribute lattice. No point restriction can represent this
subobject under the power equivalence, since its three-element
extent lattice cannot be isomorphic to any of the preceding lattices.

\section{Chu reductions and point representatives}\label{sec:discussion}

By the Galois identities, $A$ and $B$ have the same row exactly when
$F_{I}(A)=F_{I}(B)$, or equivalently $c_{I}(A)=c_{I}(B)$. Dually,
$d_{I}$ identifies equal columns. The closed carriers thus realize the
biextensional collapse of the underlying Boolean Chu space
\cite{dualbonds:chu-spaces-pratt1999chu,verified:hughes-2003-collapse}.
By \eqref{infoquotients:eq:common-kernel-congruence}, two infomorphisms
agree after collapse exactly when they induce the same bond.

\subsection{Closed Chu connections and normalized maps}
\label{sub:comparison-scope}

Kent passes from a functional infomorphism to a relational one using
the orders induced by incidence \cite{characterizations:kent-2002-dcs}.
For an infomorphism $(f,g)\colon I\to J$, the converse graph of $f$
and the graph of $g$ give a Chu connection from $J$ to $I$ in the
quantaloid of sets and relations. Its back diagonal
has membership $J(f(A),v)\Longleftrightarrow I(A,g(v))$, hence is exactly
$R_{f,g}$ of Definition~%
\ref{infoquotients:def:infomorphism-generated-bond}.
Shen, Tao, and Zhang identify connections with the same back diagonal
and give a closed representative of each class
\cite[Propositions~2.3.1--2.3.2 and Example~2.3.3]{verified:shen}.
For a bond $R$, classical derivation of its rows and columns gives
the two relations of this representative
\cite[Proposition~13]{quantaloids:tull-2020-monoidal-categories-fca}.
For fixed $A\in\X$ and $v\in\V$, their fibers satisfy
\begin{equation}
    \label{eq:chu-graph-closure}
    \begin{aligned}
        \{B\in\Y\mid R(A)\subseteq J(B)\}
         & ={\downarrow}f_{R}(A), \\
        \{u\in\U\mid R^{-1}(v)\subseteq I^{-1}(u)\}
         & ={\downarrow}g_{R}(v).
    \end{aligned}
\end{equation}
Indeed, $R(A)={\downarrow}\Phi_{R}(A)$, so the first inclusion is
equivalent to $J(B,\Phi_{R}(A))$, or $B\le G_{J}\Phi_{R}(A)$.
Dually, the second inclusion means $u\le F_{I}\Psi_{R}(v)$.
The two greatest elements recover the unique normalized pair.

\subsection{A row and column test for point representation}
\label{sub:point-representatives}

\Cref{powerfunctors:subsec:power-context-infomorphisms} tests a given
functional pair. To decide whether a bond admits such a pair, one can
apply the classical Chu-relation criterion to its singleton pairs.

\begin{corollary}[Point representatives on power contexts]
    \label{cor:point-representatives}
    Let $K$ be a bond between the power contexts of $(X,U,M)$ and
    $(Y,V,N)$, and put $xDv\iff(\{x\},\{v\})\in K$. Then $K$ is
    induced by the direct-image lift of a point infomorphism if and
    only if every row $D(x)$ is the row of some object of $Y$ and every
    column $D^{-1}(v)$ is the column of some attribute of $U$.
\end{corollary}
\begin{proof}
    By \cite[Definition~4.4 and Proposition~4.5]{munoz-quinones-chu},
    the two conditions characterize a Chu relation. Choosing row and
    column witnesses gives $N(f(x),v)\iff xDv\iff M(x,g(v))$ for
    each $x,v$. Thus $(f,g)$ is a point infomorphism inducing $D$.
    By \eqref{bondinfos:diag:classical-power-comparison}, its lift
    induces the rectangle lift of $D$, which equals $K$ by
    \Cref{categories:prop:singleton-determination-powersets}.
    Conversely, restricting any such lift to singleton pairs recovers
    the relation of its point map.
\end{proof}

In \Cref{bondinfos:ex:minimal-counterexample}, $c$ witnesses both
columns. The row test alone fails. In the power context, the object
$\varnothing$ has row generator $\{a,b\}$.

\section{Conclusion}\label{sec:conclusion}

Either normalized component determines the bond on the given lattices.
For power contexts, \Cref{cor:point-representatives} tests whether the
bond can also be represented on the original points.

The common intent closure of the image context and the polarity gives
the inverse bonds in \eqref{eq:subcontexts-polarity-comparison}.
The triangles in \eqref{eq:subcontexts-polarity-triangles} determine
the comparison uniquely. By \Cref{cor:subcontexts:join-images},
the subobject order is inclusion of families closed under arbitrary
joins in the closed-extent lattice. The two-point polarity illustrates
why this description uses closed extents even when the initial
context is given by points.

\section*{Statements and Declarations}\label{sec:ai-assistance}

\noindent\textbf{Funding.} This research received no funding.

\noindent\textbf{Competing interests.} The author has no financial or
non-financial interests relevant to this work to disclose.

\noindent\textbf{Data availability.} This work uses no empirical dataset.

\noindent\textbf{Code availability.} The supplement
\texttt{bondcatpownorms-lean.zip} contains the Lean sources, build
instructions, axiom audit and result-by-result correspondence.
The release tag is
\href{https://github.com/levants/lattice-contexts-lean/tree/bondcatpownorms-v1.19/bondcatpownorms}{%
    \texttt{bondcatpownorms-v1.19}}.

\noindent\textbf{AI assistance.} The author defined bond composition on
complete lattices, proved the category laws and gave the constructions
between bonds and infomorphisms. He proposed the identity argument in
Proposition~\ref{prop:subcontexts:object-restriction-bond} and the image
of $G_{J}\Phi_{R}$ as the intermediate lattice in
Theorem~\ref{thm:subcontexts:epi-mono-factorization}.

OpenAI Codex formulated Corollary~\ref{cor:subcontexts:restriction-image}
and drafted its first proof. The author revised it to give explicit
witnesses for the two necessary conditions. Codex corrected the formulas,
supplied the converses and extended the criterion to arbitrary monic
bonds. It also drafted \Cref{cor:subcontexts:join-images} and the
two-point example based on Moshier's polarity.

The author adopted an AI suggestion to quotient by equality of induced
incidence. Codex assisted extensively with writing, literature review and
proof checks, drafted further arguments and examples, supplied the inverse
comparison bonds and wrote the Lean~4 formalization and verification code.
Claude and Gemini reviewed the paper. Claude raised the minimality question
and drew attention to the construction of Kauer and Krupka. Gemini noted
the issue with empty joins. The author takes responsibility for the
manuscript and its correspondence with the formalization.

\printbibliography

\end{document}